\documentclass[11pt,letterpaper]{amsart}
\usepackage{fancyhdr}
\usepackage{bm}
\usepackage{hyperref}
\usepackage{graphicx} 
\usepackage{nicematrix}
\usepackage{amsthm,amssymb,amsmath}
\usepackage[T1]{fontenc}
\usepackage[utf8]{inputenc}
\usepackage{hyperref}
\usepackage{lipsum}
\usepackage{mathrsfs}
\usepackage{enumitem}
\usepackage{stmaryrd}
\usepackage{setspace}
\usepackage{yfonts}
\usepackage{float}
\usepackage{mathtools}
\usepackage{parskip}
\usepackage[all,cmtip]{xy}
\usepackage{tikz-cd}
\tikzcdset{row sep/normal=50pt, column sep/normal=50pt}
\usepackage[margin=1.1in]{geometry}

\newtheorem{lemma}{Lemma}[section]
\newtheorem{remark}[lemma]{Remark}
\newtheorem{theorem}[lemma]{Theorem}
\newtheorem{claim}[lemma]{Claim}
\newtheorem{theorem*}{Theorem}

\newtheorem{example*}[lemma]{Example}
\newtheorem{proposition}[lemma]{Proposition}
\newtheorem{corollary}[lemma]{Corollary}

\newtheorem{manualtheoreminner}{Theorem}
\newenvironment{manualtheorem}[1]{%
  \renewcommand\themanualtheoreminner{#1}%
  \manualtheoreminner
}{\endmanualtheoreminner}

\newtheorem{manualclaiminner}{Claim}
\newenvironment{manualclaim}[1]{%
  \renewcommand\themanualclaiminner{#1}%
  \manualclaiminner
}{\endmanualclaiminner}
\usepackage{blindtext}

\usepackage[backend=biber, style=numeric, sorting=nyt]{biblatex}
\title{Automorphisms and Torelli theorems for Hilbert squares and cubes}
\author{\small{Supravat Sarkar}}
\date{}
\begin{document}

\begin{abstract}
   For a smooth projective variety $X$ of dimension $\geq 3$ and a positive integer $n$, the Hilbert scheme of points $X^{[n]}$ is a smooth projective variety if and only if $n\leq 3$. We show that in this case any automorphism of $X^{[n]}$ preserves the big diagonal. Using this we show that any automorphism of $X^{[n]}$ is natural for a large class of varieties $X$. We also obtain a Torelli-type theorem: $X$ can be recovered from $X^{[n]}$ for each $n\leq 3$. As an intermediate result, we characterize when $X^{[2]}$ is Fano for a threefold $X$, and when $X^{[3]}$ is Fano for any $X$ of dimension $\geq 3$.
\end{abstract}
\maketitle
\begin{center}
\textbf{Keywords}: automorphism, Hilbert scheme
\end{center}
\begin{center}
\textbf{MSC Number}: 14J50, 14C34
\end{center}

\section{Introduction}
We work throughout over the field $k=\mathbb{C}$ of complex numbers. For a smooth projective variety $X$ of dimension $d\geq 1$ and a positive integer $n$, the Hilbert scheme of points $X^{[n]}$ parametrizing length $n$ subschemes of $X$ is a projective scheme, and is a widely studied object. The symmetries of $X^{[n]}$ provide valuable information on the geometry of $X^{[n]}$, thus the study of automorphisms of $X^{[n]}$ is a central area of research. For $d\leq 2$, it is known that $X^{[n]}$ is always a smooth projective variety. However for each $d\geq 3$, it is not even known for precisely which values of $n$ the scheme $X^{[n]}$ is a variety, that is, it is integral. But it is known that $X^{[n]}$ is a smooth projective variety precisely for $n\leq 3$, see \cite{skjelnes2020smooth}. For that reason, while investigating the automorphisms of $X^{[n]}$, we always make the assumption that $X^{[n]}$ is a smooth projective variety.

Any automorphism of $X$ induces an automorphism of $X^{[n]}$, these are called \textit{natural} automorphisms. This terminology was first introduced and studied for $d\geq 2$ in \cite{boissiere2012automorphismes}. One sees that any natural automorphism $\varphi$ of $X^{[n]}$ preserves the big diagonal $B$ parametrizing non-reduced subschemes of $X$, in the sense that $\varphi(B)=B.$ So, it is natural to study automorphisms of $X^{[n]}$ preserving $B$, they form a class larger than the class of natural automorphisms in many cases.

For $X$ a smooth projective curve of genus $g$,   natural automorphisms of $X^{[n]}$ are same as the automorphisms preserving the big diagonal by \cite[Theorem A]{bansal2026torelli}. The automorphisms of $X^{[n]}$ can be completely described when $g\neq 2$ by \cite[Proposition 1.5]{CataneseCiliberto1993}, \cite{ciliberto1993symmetric}, \cite{martens1965extended}, \cite{Ran1986Martens} and \cite{weil2009beweis}. A concise description is the following. For $g\,=\,0$, we have $X^{[n]}\cong \mathbb{P}^n$, whose automorphisms are well-known. For $g\neq 0,2$ and $n\,\neq\, g-1$, every automorphism of $X^{[n]}$ is natural. For $g\geq 3$ and $X$ hyperelliptic, every automorphism of $X^{[g-1]}$ is also natural. Finally, for $g\,\geq\, 3$ and $X$ non-hyperelliptic, $X^{[g-1]}$ has a non-natural involution, such that every automorphism of $X^{[g-1]}$ is either natural or a composition of that involution with a natural automorphism. For $g=2$, there are non-natural automorphisms in some cases, and the complete description is not known. \cite{bansal2026torelli} describes the automorphisms of a more general object: the Quot scheme of torsion quotients of vector bundles on curves.

The case $d=2$ was studied by several authors. When $X$ is not a K3 or abelian surface, then every automorphism of $X^{[n]}$ preserves the big diagonal, and consequently one can give a complete description of the automorphisms, see \cite[Theorem 5.1]{sarkar2026preservation}. See the references therein for previous works on this topic. For each $n\geq 2$, there are non-natural automorphisms, in fact automorphisms not even preserving the big diagonal, for some K3 and abelian surfaces by \cite[Theorem C]{sarkar2026preservation}. Nevertheless, every automorphism of $X^{[n]}$ preserving the big diagonal is natural for a K3 surface $X$, and when $X$ is an abelian surface one can completely characterize when there are non-natural automorphisms of $X^{[n]}$ preserving the big diagonal, see \cite[Theorem A]{bansal2025automorphisms}. In fact, for $X$ an abelian surface, one can completely describe the automorphisms of $X^{[n]}$ preserving the big diagonal, see \cite[Remark 5.15]{bansal2025automorphisms}.

For $d\geq 3$, naturality of all automorphisms of $X^{[2]}$ was shown for $X=\mathbb{P}^d$ in \cite[Theorem 4]{belmans2020automorphisms}, and for projective hypersurfaces in \cite{Wa}. In general, several examples of non-natural automorphisms of $X^{[n]}$ for $n\leq 3$ are known for $X$ an abelian variety by \cite[Theorem B]{bansal2025automorphisms} and \cite{Sas}, but all of them preserve the big diagonal. The main result of this article shows that this is always the case, a sharp contrast to the surface case.
\begin{manualtheorem}{A}\label{A}
Let $X$ be a smooth projective variety of dimension $d\geq 3$, and let $n=2$ or $3$. Then any automorphism of $X^{[n]}$ preserves the big diagonal. 
\end{manualtheorem}
Using this, we give a description of the automorphism group of $X^{[n]}$ and show that every automorphism is natural for a large class of $X$. This generalizes the results of \cite{Wa}, \cite[Theorem 4]{belmans2020automorphisms} and \cite[Theorem A(2)]{bansal2025automorphisms}.
\begin{manualtheorem}{B}\label{B}
For a smooth projective variety $X$ of dimension $\geq 3$ and $n=2$ or $3$, we have
\[
\operatorname{Aut}(X^{[n]})
\cong\operatorname{Aut}(X^{(n)})
\cong\operatorname{Aut}(X)\ltimes G_n(X),
\]
where $G_n(X)$ is the group of automorphisms of
$X^{(n)}$ which fix every point
$[nx]$ for $x\in X$.
Further, suppose $X$ is indecomposable and
one of the following holds:
\begin{enumerate}
    \item[(i)] $X$ is not a torsion bundle over a torus.
    \item[(ii)] $h^1(X,\mathcal{O}_X)\leq 1$.
\end{enumerate} Then $G_n(X)=1$, thus every automorphism of $X^{[n]}$ is natural.
\end{manualtheorem}
Here a \textit{torsion bundle over a torus} is a variety which is the total space of a fibre bundle with finite structure group over a positive-dimensional abelian variety. See \cite{horst1985decomposition} for more details. By \cite[Theorem 5.1]{bansal2026tangent}, this is equivalent to saying $\operatorname{Aut}^{0}(X)$ contains a positive dimensional complete subvariety. The group $G_n(X)$ is a discrete group, and one can completely describe it in several cases, for example when $X$ is an abelian variety, see \cite[Remark 5.15]{bansal2025automorphisms}.

We also prove the following Torelli-type theorem.
\begin{manualtheorem}{C}\label{C}
Let $X$ and $Y$ be smooth projective varieties of
dimension $d\geq 3$, and let $n=2$ or $3$.
If $X^{[n]}\cong Y^{[n]}$, then $X\cong Y$.
\end{manualtheorem}
Similar results hold for surfaces (see \cite[Theorem B]{sarkar2026preservation}), curves (see \cite[Theorem A.1]{biswas2017automorphisms}) and Quot schemes on curves (see \cite{bansal2026torelli}).

We prove Theorem \ref{A} for varieties of irregularity $>0$ in \S 4, and for varieties of irregularity $0$ in \S 5. We prove Theorems \ref{B} and \ref{C} in \S 6. In \S 3, we prove some intermediate results which are interesting in their own right. Theorem \ref{local} and Corollary \ref{Sing B} prove some local properties of $X^{[3]}$ and the punctual Hilbert scheme parametrizing length $3$ subschemes supported at a point, and describe the singular locus of the big diagonal, extending the corresponding results for surfaces, see \cite[Lemma 3.11]{bansal2025automorphisms}. Theorem \ref{Fano} characterizes when $X^{[3]}$ is Fano. Theorem \ref{Fanosquare} characterizes when $X^{[2]}$ is Fano for a threefold $X$. When $X^{[n]}$ is Fano of Picard rank $2$, the elementary contractions of $X^{[n]}$ are also described in Remarks \ref{contraction3} and \ref{contraction2}.
\section{Notation and preliminary lemmas}
\subsection{Notation and conventions}
\begin{itemize}
\item The number of elements of a set $S$ is denoted by $|S|.$
\item For a morphism $f:X\to Y$ of projective varieties, we denote the image of $f$ under reduced induced structure by $\operatorname{im} f$.
\item We will sometimes write the group structure in the Picard group in additive notation.
\item For a projective variety $X\subset \mathbb{P}^n$, the reduced scheme parametrizing lines in $X$ is denoted by $F_1(X).$
\item For a line bundle $L$ on a projective variety $X$, the complete linear system given by nonzero sections of $L$ is denoted by $|L|$. The base locus of $|L|$ is denoted by $\operatorname{Bs} |L|$.
\item For a smooth variety (not necessarily proper), and a positive integer $n$, the Hilbert scheme (or Douady space) parametrizing length $n$ subschemes of $X$ is denoted by $X^{[n]}$.
\item For a point $p$ on a complex analytic set $X$ we denote the analytic germ of $X$ at $p$ by $\langle X, p\rangle$.
\item For a positive integer $n$ and a variety $X$, $X^{(n)}$ will denote the $n$-th symmetric power of $X$, that is, the quotient of $X^n$ under the action of the symmetric group $\mathfrak{S}_n$ by permuting the factors. For an effective $0$-cycle $D$ of degree $n$ on $X$ the corresponding element of $X^{(n)}$ will be denoted by $[D].$ For $n\geq 2$ and a subset $G$ of $X$, we define $G+X^{(n-1)}$ to be the subset of $X^{(n)}$ consisting of the points $[y+\sum_{i=1}^{n-1}x_i]$ with $y\in G$ and $x_i\in X$ for all $i$. Given $x_1,x_2,\cdots, x_{n-1}\in X$, $G+\sum_{i=1}^{n-1}x_i$ is defined to be the subset of $X^{(n)}$ consisting of the points $[y+\sum_{i=1}^{n-1}x_i]$ with $y\in G$.
    \item For a smooth variety $X$ of dimension $\geq 2$, $P_X\subset X^{[3]}$ denotes the closed subset consisting of subschemes supported at a single point. For $x\in X$, $P_{X,x}$ is the closed subset of $P_X$ parametrizing length $3$ subschemes of $X$ supported at $x$. Both $P_X$ and $P_{X,x}$ are given the reduced induced structures. A length $3$ subscheme $Z$ is called \textit{curvilinear} if $Z$ is contained in a smooth (not necessarily proper) curve, and \textit{noncurvilinear} otherwise.
\item The numerical equivalence of line bundles is denoted by $\equiv$, and linear equivalence by $\sim.$
\item We will use the convention of projectivization of a vector bundle as in \cite[Chapter 2, Section 7]{hartshorne2013algebraic}.
    \item For a variety $Y$ and an integer $i$, $H_i(Y)$ and $H^i(Y)$ will denote the $i$-th singular homology and cohomology groups with $\mathbb{Q}$-coefficients, under analytic topology. The rational cohomology ring of $Y$ is denoted by $H^*(Y)$.  If $Y$ is projective of dimension $m$, $[Y]\in H_{2m}(Y)$ will denote the fundamental class.
    \item For a normal projective variety $X$, we denote $\operatorname{Pic} X$ modulo numerical equivalence by $N^1(X)$. This is a free abelian group of finite rank, and we identify it as a subgroup of $H^2(X)$ via the first Chern class map $\operatorname{Pic}(X)\xrightarrow{c_1}H^2(X).$ We define $N^1(X)_{\mathbb{Q}}:=N^1(X)\otimes \mathbb{Q}$. The nef cone of $X$ is denoted by $\operatorname{Nef}(X)$, and the closure of the effective cone of $X$ by $\overline{\operatorname{Eff}}(X)$. Both are closed convex cones in $N^1(X)\otimes {\mathbb{R}}$.
    \item For a point $x$ in a variety $X$, the Zariski tangent space of $X$ at $x$ is denoted by $T_xX$.
    \item For a variety $X$ and a positive integer $n$, $\Delta_X\subset X^n$ denotes the \textit{big diagonal}, that is, the subset of points whose coordinates are not all distinct. The \textit{small diagonal} in $X^n$ consists of points $(x,x,\cdots,x)$ for $x\in X$.
    \item The ideal sheaf of a closed subscheme $Y$ of a variety $X$ is denoted by $I_Y$.
    \item A projective variety is called \textit{indecomposable} if it is not isomorphic to a product of two varieties of positive dimension.
    \item For $1\leq i\leq 5$, $V_i$ denotes a Fano threefold of index $2$ and Picard
rank $1$ with anticanonical volume $8i$.
Thus $V_1,V_2,V_3,V_4$ and $V_5$ are members of the
deformation families $(1$-$11)$, $(1$-$12)$, $(1$-$13)$,
$(1$-$14)$ and $(1$-$15)$ in \cite{belmansfanography}, respectively.
\item Given $X$ and $n$ as in Theorem \ref{A}, and a line bundle
$L$ on $X$, we have a tautological vector bundle
$L^{[n]}$ on $X^{[n]}$ of rank $n$.
It is defined as follows: let
$\mathcal{Z}\subset X\times X^{[n]}$ be the universal
subscheme, and let $p:\mathcal{Z}\to X$ and
$q:\mathcal{Z}\to X^{[n]}$ be the projections.
Then $L^{[n]}:=q_*p^*L.$
The fibre of $L^{[n]}$ at $Z\in X^{[n]}$ is naturally
identified with $H^0(Z,L|_Z)$.
We also have a natural isomorphism $H^0(X^{[n]},L^{[n]})\cong H^0(X,L).$
See \cite[Section 3.2]{agostini2025determinantal} for details.
\end{itemize} 
\subsection{Picard group of Hilbert squares and cubes}
Let $X$ and $n$ be as in Theorem \ref{A}, let $\varphi:X^{[n]}\to X^{(n)}$ be the Hilbert--Chow morphism, $B$ the big diagonal in $X^{[n]}$ and $q:X^n\to X^{(n)}$ the quotient map. By \cite[Lemma 3.9]{bansal2025automorphisms}, $\varphi$ has relative Picard rank $1$. Let $E=(\det\mathcal{O}_X^{[n]})^{-1}\in\operatorname{Pic}(X^{[n]})$, where $\mathcal{O}_X^{[n]}$ is the tautological vector bundle on $X^{[n]}$. So $B\sim 2E$, \cite[Section 3.2]{agostini2025determinantal}. 

For a subvariety $V$ of $X^{(n)}$ not contained in
$\varphi(B)$, we denote the strict transform of $V$
in $X^{[n]}$ by $\widetilde{V}$ throughout this article.
For $[D]\in X^{(n)}\setminus\varphi(B)$, the point
$\varphi^{-1}([D])$ of $X^{[n]}$ is denoted by
$\widetilde{[D]}$.
    
    For a line bundle $L$ on $X$, there is a unique line bundle $\widehat{L}$ on $X^{(n)}$ such that $q^*\widehat{L}\cong L^{\boxtimes n},$
see \cite{Fo}. The map $L\mapsto \widehat{L}$ gives an isomorphism between $\operatorname{Pic}(X)$ and $\operatorname{Pic}(X^{(n)})$ when $h^1(X,\mathcal{O}_X)=0$. For example, $2\widehat{K_X}\sim 2K_{X^{(n)}}$. Also, $\widehat{K_X}\sim K_{X^{(n)}}$ in $\operatorname{Cl}(X^{(n)})$ if and only if $K_{X^{(n)}}$ is Cartier, if and only if $\dim X$ is even, see \cite[Theorem 1 (iii)]{BSV3}.

Define the line bundle $\widetilde{L}$ on $X^{[n]}$ by $\widetilde{L}=\varphi^*\widehat{L}$. This gives an injection $\operatorname{Pic}(X)\hookrightarrow
\operatorname{Pic}(X^{[n]})$. When $h^1(X,\mathcal{O}_X)=0$,
the image of this injection is the same as $\varphi^*(\operatorname{Pic}(X^{(n)}))$. We have $\det L^{[n]}\sim\widetilde{L}-E,$ see \cite[Section 3.2]{agostini2025determinantal}. Also,
\begin{equation}\label{canonical}
K_{X^{[n]}}\sim\widetilde{K_X}+(d-2)E.
\end{equation} For $n=2$, this is proved in \cite[Preliminaries]{Wa}, and for $n=3$, this can be deduced from the $n=2$ case working locally over a general point of $\varphi(B)$ and using the local description in \cite[Lemma 2.2]{BSV3}.

Let $B_0\subset B$ be the locus of subschemes whose associated $0$-cycle is of the form $\left[2x+\sum_{i=3}^n x_i\right],$
for $x,x_3,\ldots,x_n$ distinct. Then $B_0$ is a projective bundle over $\varphi(B_0)$, and
\begin{equation}\label{E|B0}
E|_{B_0}=\mathcal{O}_{B_0}(-1)
\qquad\text{in }\operatorname{Pic}(B_0)\otimes\mathbb{Q},
\end{equation}
by the same proof as in \cite[Claim 4.1]{sarkar2026preservation}. Together with \eqref{canonical}, this also shows that $-K_{X^{[n]}}$ is $\varphi$-ample.

By \cite[Corollary 3.17]{wilson2000birational}, We have a short exact sequence
\[
0\longrightarrow\operatorname{Pic}(X^{(n)})
\xrightarrow{\varphi^*}\operatorname{Pic}(X^{[n]})
\longrightarrow\mathbb{Z}\longrightarrow 0.
\]
Here the last map is defined by $M\mapsto M\cdot\ell$, where $\ell$ is a line in a fibre of the projective bundle $B_0\to\varphi(B_0)$; this map is surjective by \eqref{E|B0}. See also \cite[Preliminaries]{Wa}.
Thus 
\[
\operatorname{Pic}(X^{[n]})
=\varphi^*(\operatorname{Pic}(X^{(n)}))
\oplus\mathbb{Z}\cdot E.
\]

For $\alpha\in N^1(X)$ we similarly define $\widehat{\alpha}\in N^1(X^{(n)})$ and $\widetilde{\alpha}\in N^1(X^{[n]})$. This gives an injection $N^1(X)\hookrightarrow N^1(X^{[n]})$ which has  image $\varphi^*(N^1(X^{(n)}))$ when $h^1(X,\mathcal{O}_X)=0$. We also have
\begin{equation}\label{Pic decomposition}
N^1(X^{[n]})
=\varphi^*(N^1(X^{(n)}))
\oplus\mathbb{Z}\cdot\delta,
\end{equation}
where $\delta=c_1(E)\in N^1(X^{[n]})$.

We will also need the following.
\begin{lemma}\label{lem:first}
Suppose $\alpha\in N^1(X)_{\mathbb{Q}}$ has nilpotency index
$k+1$ in $H^*(X)$. Then
\begin{enumerate}
    \item[(i)] $\widetilde{\alpha}\in H^2(X^{[n]})$ has
    nilpotency index $nk+1$.

    \item[(ii)] $\delta\widetilde{\alpha}^{(n-1)k+1}=0$
    in $H^*(X^{[n]})$.
\end{enumerate}
\end{lemma}

\begin{proof}
\underline{$(i):$} By the K\"unneth theorem, one easily sees that $q^*\widehat{\alpha}=\sum_{i=1}^n p_i^*\alpha$
has nilpotency index $nk+1$. As $q^*$ and $\varphi^*$ are
injective on $H^*$ by Lemma \ref{inj}, we see that $\widehat{\alpha}$ and
$\widetilde{\alpha}$ also have nilpotency index $nk+1$.

\medskip

\underline{$(ii):$} By Poincar\'e duality, it suffices to show
\[
\widetilde{\alpha}^{(n-1)k+1}\delta\cap[X^{[n]}]=0
\]
in $H_*(X^{[n]})$.

Let $i:B\hookrightarrow X^{[n]}$ and
$j:\varphi(B)\hookrightarrow X^{(n)}$ be the inclusions, and
$\varphi_1:B\to\varphi(B)$ the restriction of $\varphi$.
We have in $H_*(X^{[n]})$,
\[
\begin{aligned}
\widetilde{\alpha}^{(n-1)k+1}\delta\cap[X^{[n]}]&=\frac{1}{2}\widetilde{\alpha}^{(n-1)k+1}
c_1(\mathcal{O}_{X^{[n]}}(B))\cap[X^{[n]}]=\frac{1}{2}\widetilde{\alpha}^{(n-1)k+1}\cap i_*[B]\\
&=\frac{1}{2}i_*\left(
i^*\widetilde{\alpha}^{(n-1)k+1}\cap[B]\right)=\frac{1}{2}i_*\left(
\varphi_1^*j^*\widehat{\alpha}^{(n-1)k+1}\cap[B]\right).
\end{aligned}
\]
So it suffices to show that $(j^*\widehat{\alpha})^{(n-1)k+1}=0
\text{ in }H^*(\varphi(B)).$

Let $S=X\times X^{n-2}$. Define
\[
f:S\longrightarrow X^n
\]
by
\[
f(x,x_3,\ldots,x_n)=(x,x,x_3,\ldots,x_n),
\]
and let $\nu=q\circ f$. As $n=2$ or $3$, one sees that $\nu:S\to\varphi(B)$ is bijective, hence is a homeomorphism in analytic topology, thus induces isomorphism on $H^*$. It therefore suffices
to show that
\begin{equation}
(\nu^*\widehat{\alpha})^{(n-1)k+1}=0
\quad\text{in }H^*(S).
\label{eq:nilpotency-vanishing}
\end{equation}

Since $q^*\widehat{\alpha}=\sum_{i=1}^n p_i^*\alpha$, we have
\[
\nu^*\widehat{\alpha}
=2\pi^*\alpha+\sum_{i=3}^n\pi_i^*\alpha,
\]
where $\pi=p_1\circ f=p_2\circ f$ and
$\pi_i=p_i\circ f$ for $3\leq i\leq n$.
Now \eqref{eq:nilpotency-vanishing} follows since
$\alpha^{k+1}=0$.
\end{proof}
\subsection{Some Lemmas}
We will need the following Lemmas.
\begin{lemma}\label{inj}
Suppose $f:X\to Y$ is a surjective map of projective
varieties with only quotient singularities.
Then $f^*$ is injective on $H^*$.
\end{lemma}

\begin{proof}
By \cite[Corollary 1.5]{steenbrink1974mixed}, the canonical
Hodge structure on $H^k(Y)$ is pure of weight $k$
for all $k\geq 0$.
Now the Lemma follows from
\cite[Theorem 5.41]{peters2008mixed}.
\end{proof}
\begin{lemma}\label{seshadri}
Let $L$ be a line bundle on a projective variety $X$.
Suppose $\operatorname{Bs}|L|$ is finite, and the morphism
\[
X\setminus\operatorname{Bs}|L|
\xrightarrow{\psi}\mathbb{P}(H^0(X,L))
\]
defined by $|L|$ is quasi-finite. Then $L$ is ample.
\end{lemma}

\begin{proof}
Let $C$ be an irreducible curve in $X$ and $x\in C$.
There is $D\in|L|$ with $x\in D$ and $C\not\subset D$:
for $x\in\operatorname{Bs}|L|$, this follows as
$C\not\subset\operatorname{Bs}|L|$ by finiteness of
$\operatorname{Bs}|L|$; for
$x\notin\operatorname{Bs}|L|$, this follows from
quasi-finiteness of $\psi$. So
\[
L\cdot C=D\cdot C\geq
\operatorname{mult}_xD\cdot\operatorname{mult}_xC
\geq\operatorname{mult}_xC,
\]
hence
\[
\frac{L\cdot C}{\operatorname{mult}_xC}\geq 1.
\]
By Seshadri's criterion of ampleness
\cite[Theorem 1.4.13]{lazarsfeld2017positivity}, $L$ is ample.
\end{proof}
\begin{lemma}\label{algebraic}
Let $L$ and $M$ be line bundles on projective varieties
$X$ and $Z$, respectively. Let
\[
s\in H^0(X,L)^{\otimes 2}\otimes H^0(Z,M)
=H^0(X^2\times Z,L^{\boxtimes 2}\boxtimes M)
\]
be nonzero and invariant under the interchange of the
first two factors. Also assume that $s$ vanishes on
$\Delta_X\times Z$.
Let
\[
U:=X\setminus\operatorname{Bs}|L|
\xrightarrow{\psi}\mathbb{P}(H^0(X,L))
\]
be the morphism defined by $|L|$, and let $x_1,x_2\in U$
be such that $\psi(x_1)=\psi(x_2)$.
Then $s$ vanishes at $(x_1,x_2,z)$ with multiplicity
$\geq 2$ for all $z\in Z$.
\end{lemma}

\begin{proof}
Let $Y=\overline{\psi(U)}$ and
$\mathbb{P}=\mathbb{P}(H^0(X,L))$.
We can regard $s$ as a nonzero section $\widetilde{t}$ in $H^0(\mathbb{P},\mathcal{O}_{\mathbb{P}}(1))^{\otimes 2}
\otimes H^0(Z,M)$
invariant under the interchange of the first two factors.
Now $\widetilde{t}$ induces a nonzero section
\[
t\in H^0(Y,\mathcal{O}_Y(1))^{\otimes 2}
\otimes H^0(Z,M)
=H^0(Y^2\times Z,\mathcal{O}_Y(1)^{\boxtimes 2}
\boxtimes M)
\]
invariant under the interchange of the first two factors,
and $s|_{U^2\times Z}$ is the pullback of $t$ under the
dominant morphism $U^2\times Z\longrightarrow Y^2\times Z.$
As $s$ vanishes on $\Delta_X\times Z$, we get that $t$
vanishes on $\Delta_Y\times Z$.
So, replacing $X$ by $Y$, we may assume that $X\subset \mathbb{P}$,
$L=\mathcal{O}_X(1)$, and $x_1=x_2$.
It suffices to show
\[
s\in H^0\left(X^2\times Z,
(L^{\boxtimes 2}\boxtimes M)
\otimes I_{\Delta\times Z}^2\right),
\]
where $\Delta=\Delta_X$.

We can write $s=\sum_i z_i\otimes w_i,$
where $z_i\in H^0(X,L)^{\otimes 2}$ is symmetric and
vanishes on $\Delta$, and $w_i\in H^0(Z,M)$.
It suffices to show that each $z_i\in H^0(X^2,L^{\boxtimes 2}\otimes I_\Delta^2).$
Thus, we can assume that $Z$ is a point.

Let $\tau$ denote the interchange of the two factors of
$X^2$. Using \cite[Proposition 8.1A]{hartshorne2013algebraic},
one easily sees that $\tau$ acts as multiplication by
$-1$ on the sheaf $I_\Delta/I_\Delta^2$ on $\Delta$.
Clearly, $\tau$ acts as identity on
$L^{\boxtimes 2}|_\Delta$. Thus $\tau$ acts as
multiplication by $-1$ on the sheaf $L^{\boxtimes 2}|_\Delta\otimes\frac{I_\Delta}{I_\Delta^2}$
on $\Delta$. Thus
$L^{\boxtimes 2}|_\Delta\otimes(I_\Delta/I_\Delta^2)$
has no nonzero $\tau$-invariant global section.

Now note that $s$ induces a $\tau$-invariant global
section $\overline{s}$ of $L^{\boxtimes 2}\otimes\frac{I_\Delta}{I_\Delta^2}
=L^{\boxtimes 2}|_\Delta\otimes
\frac{I_\Delta}{I_\Delta^2}.$
Thus $\overline{s}=0$. This implies $s\in H^0(X^2,L^{\boxtimes 2}\otimes I_\Delta^2),$
as desired.
\end{proof}
\begin{lemma}\label{fibreproduct}
Let $u:X\to Y$ be a contraction of normal projective varieties
with $\dim Y\geq 2$. Then for all $n\in\mathbb{N}$,
$(u^n)^{-1}(\Delta_Y)$ has codimension at least $2$
in $X^n$.
\end{lemma}

\begin{proof}
For $1\leq i<j\leq n$, let $p_{ij}:X^n\to X^2$
be the projection onto the $i$-th and $j$-th factors.
Since
\[
(u^n)^{-1}(\Delta_Y)
=\bigcup_{1\leq i<j\leq n}p_{ij}^{-1}(X\times_Y X),
\]
it suffices to show that $\dim(X\times_Y X)\leq 2d-2$,
where $d=\dim X$.

Let $S$ be the set of points $y\in Y$ with
$\dim u^{-1}(y)\geq d-1$.
Since $\dim Y\geq 2$, one easily sees that $S$ is finite.
So $u^{-1}(S)$ is either empty or has dimension $d-1$.
Consider the projection onto the first factor
$\pi:X\times_Y X\to X$.
For $x\in X$, we have
$\pi^{-1}(x)\cong u^{-1}(u(x))$.
So, for $x\notin u^{-1}(S)$, we have
$\dim\pi^{-1}(x)\leq d-2$, and for $x\in u^{-1}(S)$,
$\dim\pi^{-1}(x)=d-1$.
Thus, $\dim\pi^{-1}(X\setminus u^{-1}(S))\leq 2d-2$
and $\dim\pi^{-1}(u^{-1}(S))\leq 2d-2.$
Hence $\dim(X\times_Y X)\leq 2d-2$, completing the proof.
\end{proof}
\begin{lemma}\label{Voisin}
Let $X$ be a smooth projective variety of dimension
$d\geq 3$, and $n=2$ or $3$.
Let $\varphi:X^{[n]}\to X^{(n)}$ be the Hilbert--Chow
morphism. If $Y$ is a projective variety of dimension
$\geq 2$ which admits a finite map to an abelian
variety, then any morphism $f:X^{[n]}\to Y^{(n)}$
factors through $\varphi$.
\end{lemma}

\begin{proof}
Fix $x\in X$, so $[nx]\in X^{(n)}$.
Let $P_x=\varphi^{-1}([nx])_{\mathrm{red}}$.
Note that $P_x$ is a rational variety of dimension
$(n-1)(d-1)$: for $n=3$, this follows from
\cite[Lemma 3.7]{bansal2025automorphisms}, and for $n=2$, we in fact have
$P_x\cong\mathbb{P}^{d-1}$.
As $\varphi$ is a contraction of relative Picard rank $1$,
it suffices to show that $f|_{P_x}:P_x\to Y^{(n)}$
contracts some curve, that is, is not finite.
This will in turn follow if we can show that
$\dim f(P_x)<(n-1)(d-1)$.

Let $u:Y\to A$ be a finite map to an abelian variety $A$,
and $u_n:Y^{(n)}\to A^{(n)}$ the induced finite map.
The subvariety $u_nf(P_x)$ of $A^{(n)}$ is rationally
connected, thus any two points of $u_nf(P_x)$ are
rationally equivalent $0$-cycles of degree $n$ in $A$,
see \cite[Example 1.63]{fulton2013intersection}.
By \cite[Theorem 4.1]{voisin2018chow}, we have $\dim u_nf(P_x)\leq n-1.$
As $u_n$ is finite, we get
\[
\dim f(P_x)\leq n-1<(n-1)(d-1),
\]
completing the proof.
\end{proof}
\section{Some results on Hilbert squares and cubes}
For smooth projective variety $X$ of dimension $\geq 2$, the big diagonal of $X^{[2]}$ is smooth, in fact, is isomorphic to $\mathbb{P}_X(\Omega_X)$. But the big diagonal in $X^{[3]}$ is singular. We can study its singularity using the following result.
\begin{theorem}\label{local}
Let $X$ be a smooth variety of dimension $d\geq 2$,
 and $Z\in P_X$
corresponds to a noncurvilinear subscheme.
Then we have isomorphism of germs,
    \[
    \langle P_X,Z\rangle\cong\langle S,0\rangle\times\langle \mathbb{A}^{3d-4},0\rangle,
    \]
    where $S\subset\mathbb{A}^4$ is the affine cone over
    the twisted cubic curve.
\end{theorem}
\begin{proof}
We can assume $X=\mathbb{A}^d$, and $Z$ corresponds to
the subscheme $\operatorname{Spec}
\frac{\mathbb{C}[x_1,\ldots,x_d]}
{(x_1,x_2)^2+(x_3,\ldots,x_d)}.$ Let $Z_0$ be the subscheme $\operatorname{Spec}
\frac{\mathbb{C}[x_1,x_2]}
{(x_1,x_2)^2}$ of $\mathbb{A}^2$. We will first construct an isomorphism of germs
\[
    \langle (\mathbb{A}^2)^{[3]},Z_0\rangle
    \times\langle \mathbb{A}^{3d-6},0\rangle \xrightarrow{\cong} \langle X^{[3]},Z\rangle,
    \]

Let $U\subseteq(\mathbb{A}^2)^{[3]}$ be the space of
subschemes $W_0$ not contained in any line, or equivalently, such that $1,x_1,x_2$ form a basis of
$H^0(W_0,\mathcal{O}_{W_0})$.
Thus $U$ is a Zariski open neighborhood of $Z_0$, see
\cite[Proposition 2.1]{haiman1998t} for example. We will in fact construct an open immersion
of varieties
\[
U\times\mathbb{A}^{3d-6}
\xrightarrow{\psi}(\mathbb{A}^d)^{[3]}
\]
with $\psi(Z_0,0)=Z$. 

Identify $\mathbb{A}^{3d-6}$ with the vector space of
affine linear maps $f:\mathbb{C}^2\to\mathbb{C}^{d-2}$.
Given $f\in\mathbb{A}^{3d-6}$, we have an affine linear
embedding $\widetilde{f}:\mathbb{C}^2\to\mathbb{C}^d$
given by $\widetilde{f}(\underline{x})=(\underline{x},f(\underline{x}))$ for
$\underline{x}\in\mathbb{C}^2$.
For $W_0\in U$, define $\psi(W_0,f)$ to be the
subscheme $\widetilde{f}(W_0)$ of $\mathbb{A}^d$.
Clearly, $\psi(Z_0,0)=Z$.

To show that $\psi$ is an open immersion, it suffices
to show that $\psi$ is injective. Indeed, since both
the domain and codomain of $\psi$ are smooth of the
same dimension, injectivity of $\psi$ would imply that
$\psi$ is birational and quasi-finite, hence is an
open immersion by Zariski's main theorem.

So let $\psi(W_1,f_1)=\psi(W_2,f_2)$ for some length
$3$ subschemes $W_1,W_2$ of $\mathbb{A}^2$ not contained
in any line, and affine linear maps
$f_1,f_2:\mathbb{C}^2\to\mathbb{C}^{d-2}$.
The subscheme $\widetilde{f}_1(W_1)=\widetilde{f}_2(W_2)$
is contained in both the planes $\widetilde{f}_1(\mathbb{A}^2)$
and $\widetilde{f}_2(\mathbb{A}^2)$.
If $f_1\neq f_2$, then $\widetilde{f}_1(\mathbb{A}^2)$
and $\widetilde{f}_2(\mathbb{A}^2)$ are distinct planes,
thus their intersection $L$ has dimension $\leq 1$.
Since $\widetilde{f}_1:\mathbb{A}^2\to
\widetilde{f}_1(\mathbb{A}^2)$ is an isomorphism,
$\widetilde{f}_1^{-1}(L)\subset\mathbb{A}^2$ is an affine
linear subspace of dimension $\leq 1$.
Since $\widetilde{f}_1(W_1)\subset L$, we have
$W_1\subset\widetilde{f}_1^{-1}(L)$, a contradiction
as $W_1$ is not contained in any line.
So $f_1=f_2$. Thus $W_1=W_2$ also, as
$\widetilde{f}_1:\mathbb{A}^2\to
\widetilde{f}_1(\mathbb{A}^2)$ is an isomorphism.
So $\psi$ is injective, hence an open immersion.

Now note that
\[
\psi^{-1}(P_{\mathbb{A}^d})
=(P_{\mathbb{A}^2}\cap U)\times\mathbb{A}^{3d-6}
\cong(P_{\mathbb{A}^2,0}\cap U)\times\mathbb{A}^{3d-4}.
\]
Finally, $P_{\mathbb{A}^2,0}$ is isomorphic to the projective
cone over the twisted cubic, see
\cite[Section IV]{brianccon1977description} or
\cite[Section 1.1, page 5]{lehn1999chern}.
This completes the proof.
\end{proof}

\begin{corollary}\label{Sing B}
Let $X$ be a smooth variety of dimension $d\geq 2$,
and $B$ the big diagonal in $X^{[3]}$.
Then $\operatorname{Sing}(B)=P_X$, and
$\operatorname{Sing}(P_X)$ is the space of noncurvilinear
subschemes.
Moreover, $P_X$ and each $P_{X,x}$ are normal and irreducible.
\end{corollary}
\begin{proof}
By \cite[Lemma 3.7]{bansal2025automorphisms}, $P_{X,x}$ is irreducible of dimension $2(d-1)$. Thus each fibre of the natural map $P_X\to X$ is irreducible of the same dimension, hence $P_X$ is irreducible by \cite[Proposition 5.5.1]{mustataAG}.

For the remaining assertions we can assume $X=\mathbb{A}^d$. By Theorem~\ref{local} and the projective normality of the twisted cubic curve, $P_X$ is singular and normal at each noncurvilinear subscheme.
At a curvilinear subscheme, one can
show that $P_X$ is smooth using
\cite[Lemma 3.2]{JT}.
This gives the description of $\operatorname{Sing}(P_X)$, and also shows $P_X$ is normal. 

Since $B$ is smooth along $B_0=B\setminus P_X$,
we have $\operatorname{Sing}(B)\subseteq P_X$.
If $\psi$ is as in the proof of
Theorem~\ref{local}, we have
\[
\psi^{-1}(B)=(B_{\mathbb{A}^2}\cap U)
\times\mathbb{A}^{3d-6}
\]
and
\[
\psi^{-1}(P_{\mathbb{A}^d})
=(P_{\mathbb{A}^2}\cap U)\times\mathbb{A}^{3d-6},
\]
where $B_{\mathbb{A}^2}$ is the big diagonal of
$(\mathbb{A}^2)^{[3]}$.
By \cite[Lemma 3.11]{bansal2025automorphisms}, we have
$\operatorname{Sing}(B_{\mathbb{A}^2})=P_{\mathbb{A}^2}$.
Thus $Z\in\operatorname{Sing}(B)$ and
$\langle \operatorname{Sing}(B),Z\rangle=\langle P_X,Z\rangle.$
Hence $\operatorname{Sing}(B)$ contains an analytic open
neighbourhood of $Z$ in $P_X$. As 
Since $P_X$ is irreducible, this forces $\operatorname{Sing}(B)=P_X$.

Also, if $Z$ is supported at $x=0$, we have
\[
\psi^{-1}(P_{X,x})
=(P_{\mathbb{A}^2,0}\cap U)\times\mathbb{A}^{2d-4},
\]
where $\mathbb{A}^{2d-4}\subset\mathbb{A}^{3d-6}$ is the
space of linear maps $\mathbb{C}^2\to\mathbb{C}^{d-2}$.
Since $P_{\mathbb{A}^2,0}$ is the projective cone over
the twisted cubic, it is normal. Thus $P_{X,x}$ is normal
near every noncurvilinear subscheme.
At any curvilinear subscheme,
$P_{X,x}$ is smooth by \cite[Lemma 3.2]{JT}.
Thus $P_{X,x}$ is normal.
\end{proof}

\begin{remark}
The above corollary shows that taking normalization in
\cite[Lemma 3.7]{bansal2025automorphisms} is unnecessary. Note that we have a precise
geometric description of $P_{X,x}$ by
\cite[Remark 3.8]{bansal2025automorphisms}.
\end{remark}
\begin{corollary}\label{tansum}
Let $X$ be a smooth variety of dimension $\geq 2$, and
let $Z\in P_X$ be arbitrary. Suppose $S_1,S_2,S_3$
are subvarieties of $P_X$ containing $Z$ and smooth
at $Z$. Then
\[
T_ZS_1+T_ZS_2+T_ZS_3\neq T_Z(X^{[3]}).
\]
\end{corollary}

\begin{proof}
Let $P:=P_X$. If $Z$ is curvilinear, then $P$ is smooth at $Z$,
see \cite[Lemma 3.2]{JT}. Thus
\[
T_ZS_1+T_ZS_2+T_ZS_3
\subseteq T_ZP\subsetneq T_Z(X^{[3]}).
\]
So assume $Z$ is not curvilinear.

Let $\pi:\langle P,Z\rangle\to\langle S,0\rangle$ be the composition of the
isomorphism in Theorem~\ref{local} with the projection
to $\langle S,0\rangle$. As $T_Z(X^{[3]})=T_ZP$, it suffices to show that $\sum_{i=1}^3 d\pi(T_ZS_i)\neq T_0S.$
Since $T_0S=T_0\mathbb{A}^4$ has dimension $4$, it suffices
to show that $\dim d\pi(T_ZS_i)\leq 1$ for each $i$.

Suppose $\dim d\pi(T_ZS_i)\geq 2$ for some $i$.
So there is a subvariety $S_i'$ of $S_i$ of dimension $\geq 2$, containing $Z$ and smooth at $Z$, such that $d\pi:T_ZS_i'\longrightarrow T_0S=T_0\mathbb{A}^4$
is injective.
By \cite[Theorem 1.7.8]{guinotes}, the map on analytic local rings $\mathcal{O}_0^{\mathrm{an}}(\mathbb{A}^4)
\longrightarrow\mathcal{O}_Z^{\mathrm{an}}(S_i')$
is surjective, thus the map $\mathcal{O}_0^{\mathrm{an}}(S)
\xrightarrow{g}\mathcal{O}_Z^{\mathrm{an}}(S_i')$
is surjective. As $S$ is a normal surface, so $\mathcal{O}_0^{\mathrm{an}}(S)$ is an integral domain of  
Krull dimension $2$. Also, $\mathcal{O}_Z^{\mathrm{an}}(S_i')$
has Krull dimension $\geq 2$. This forces
$g$ to be injective also, thus $g$ is an isomorphism.
But that implies $S$ to be smooth at $0$, a contradiction.
\end{proof}

For a smooth projective surface $X$ and integer $n\geq 2$, note that $X^{[n]}$ is never Fano, as it is a crepant resolution of $X^{(n)}$. For a smooth projective curve $C$, using the Abel-Jacobi map one easily sees that $C^{[n]}$ is Fano if and only if $C\cong\mathbb{P}^1$. In next two theorems we proceed to characterize when $X^{[n]}$ is Fano for $\dim X\geq 3$ and $n=2$ or $3$. For $n=3$ the classification is complete, whereas for $n=2$ we get complete classification for threefolds.

\begin{theorem}\label{Fano}
Let $X$ be a smooth projective variety of dimension $d\geq 3$.
Then $X^{[3]}$ is Fano if and only if
$X\cong\mathbb{P}^3,Q^3$ or $\mathbb{P}^4$.
In this case, $\operatorname{Nef}(X^{[3]})$ is generated by $\widetilde{A}$ and $2\widetilde{A}-E$, where $A=\mathcal{O}_X(1)$ and $E$ is as in \S 2.2.
\end{theorem}

\begin{proof}
We follow the notation of \S 2.2.

\underline{Step 1:} Suppose $X^{[3]}$ is Fano. We prove that
$X\cong\mathbb{P}^d$ or $Q^d$.

First we show that $X$ is Fano. Let $A$ be an ample line
bundle on $X$. It suffices to show that $-K_X-\epsilon A$
is nef for all sufficiently small $\epsilon>0$.
Let $C$ be an irreducible curve in $X$ and choose distinct
points $x,y\notin C$.  Let $C'=\{x\}\times\{y\}\times C$, a curve in $X^3$,
with $q(C')$ disjoint from $\varphi(B)$.
Since $X^{[3]}$ is Fano, $-K_{X^{[3]}}-\epsilon\widetilde{A}$
is ample for all sufficiently small $\epsilon>0$.
So, since $\widetilde{q(C')}$ is an irreducible curve
in $X^{[3]}$ disjoint from $B$, we have
\[
\begin{aligned}
0
&<(-K_{X^{[3]}}-\epsilon\widetilde{A})\cdot \widetilde{q(C')}=-\widetilde{(K_X+\epsilon A)}\cdot \widetilde{q(C')}=-\widehat{(K_X+\epsilon A)}\cdot q_*(C')\\
&=-q^*\widehat{(K_X+\epsilon A)}\cdot C'=-(K_X+\epsilon A)^{\boxtimes 3}\cdot C'=-(K_X+\epsilon A)\cdot C.
\end{aligned}
\]
Thus $-(K_X+\epsilon A)$ is nef, hence $X$ is Fano.

Now we show that $X\cong\mathbb{P}^d$ or $Q^d$.
By \cite[Theorem 1.3]{dedieu2015numerical}, it suffices to show that $X$ has pseudoindex $\geq d.$ So let $C$ be a rational curve in $X$. We need to show that
\begin{equation}\label{eq:anticanonical-degree}
-K_X\cdot C\geq d.
\end{equation}

Let $\nu:\mathbb{P}^1\to X$ be the composition of the
normalization of $C$ with the inclusion of $C$ in $X$.
This induces a map
\[
\nu_3:(\mathbb{P}^1)^{(3)}=\mathbb{P}^3
\longrightarrow X^{(3)},
\]
which is birational onto its image.
Let $\ell$ be a general line in $\mathbb{P}^3$, and
$\Gamma\subset X^{[3]}$ be the strict transform of
$\nu_3(\ell)$.
So there is a birational morphism $\eta:\ell\to\Gamma$
such that the composition
\[
\ell\xrightarrow{\eta}\Gamma
\xrightarrow{\varphi}\nu_3(\ell)
\]
is the same as $\nu_3|_\ell$.
Clearly, $\eta$ is the normalization map of $\Gamma$.

The big diagonal $\Delta$ in $(\mathbb{P}^1)^{(3)}
=\mathbb{P}^3$ is a degree $4$ discriminant hypersurface,
and $\eta(\Delta\cap\ell)\subset B$, as
$\nu_3(\Delta\cap\ell)\subset\varphi(B)$.
As $\Delta\cap\ell$ consists of $4$ distinct points for
$\ell$ general, we see that $\eta^{-1}(B\cap\Gamma)$ has
at least $4$ points.
So $B\cdot\Gamma\geq 4$, hence $E\cdot\Gamma\geq 2$.

Now by ampleness of $-K_{X^{[3]}}$ and \eqref{canonical},
we have
\[
\begin{aligned}
1
&\leq -K_{X^{[3]}}\cdot\Gamma=-\widehat{K_X}\cdot\nu_3(\ell)-(d-2)E\cdot\Gamma\leq -\widehat{K_X}\cdot\nu_3(\ell)-2(d-2).
\end{aligned}
\]
Thus
\[
-\widehat{K_X}\cdot\nu_3(\ell)\geq 2d-3\geq d.
\]
So, to show \eqref{eq:anticanonical-degree}, it suffices
to show that
$\widehat{K_X}\cdot\nu_3(\ell)=K_X\cdot C$.
Clearly, this would follow if we can show
\begin{equation}\label{weird}
\nu_3^*\widehat{K_X}\cong
\mathcal{O}_{\mathbb{P}^3}(K_X\cdot C).
\end{equation}

We have a commutative diagram
\[
\begin{tikzcd}
(\mathbb{P}^1)^3
\arrow[r,"\nu^3"] \arrow[d,"q_0"']
& X^3 \arrow[d,"q"]\\
\mathbb{P}^3 \arrow[r,"\nu_3"']
& X^{(3)}
\end{tikzcd}
\]
where $q_0$ is the quotient map
$(\mathbb{P}^1)^3\to(\mathbb{P}^1)^{(3)}
=\mathbb{P}^3$.

We have
\[
\begin{aligned}
q_0^*\nu_3^*\widehat{K_X}
&=(\nu^3)^*q^*\widehat{K_X}\cong(\nu^3)^*(K_X^{\boxtimes 3})\cong(\nu^*K_X)^{\boxtimes 3}\cong\mathcal{O}_{\mathbb{P}^1}
(K_X\cdot C)^{\boxtimes 3}\cong q_0^*\mathcal{O}_{\mathbb{P}^3}(K_X\cdot C).
\end{aligned}
\]
Since $q_0^*$ is injective on Picard groups, we get
\eqref{weird}, hence $X\cong\mathbb{P}^d$ or $Q^d$.

\underline{Step 2:} Suppose $X$ is $\mathbb{P}^d$ or
$Q^d$. Let $A=\mathcal{O}_X(1)$ and
$E=(\det\mathcal{O}_X^{[3]})^{-1}$.
By \cite[Lemma 4.11]{chiantini2015almost},
$\mathcal{O}_{\mathbb{P}^{d+1}}(2)$ is $2$-very ample,
hence so is $\mathcal{O}_X(2)=2A$.
Hence $(2A)^{[3]}$ is globally generated, see
\cite[Section 3.2]{agostini2025determinantal}. So $\det((2A)^{[3]})$ is also globally
generated. We have
\[
\det((2A)^{[3]})=2\widetilde{A}-E,
\]
see \cite[Section 3.2]{agostini2025determinantal}.

For a line $\ell$ in $X$, the natural map
\[
H^0(\ell,\mathcal{O}_{\ell}(2))
\longrightarrow H^0(Z,\mathcal{O}_Z(2))
\]
is an isomorphism for all $Z\in\ell^{[3]}$.
So $(2A)^{[3]}|_{\ell^{[3]}}$ is trivial.
Thus $2\widetilde{A}-E$ is trivial on each such $\ell^{[3]}$.
This shows that $2\widetilde{A}-E$ is globally generated
but not ample.

So $\widetilde{A}$ and $2\widetilde{A}-E$ span the two rays
of $\operatorname{Nef}(X^{[3]})$.
If $r\in\mathbb{Z}$ is such that $-K_X=\mathcal{O}_X(r)$,
then
\[
\begin{aligned}
-K_{X^{[3]}}
&=r\widetilde{A}-(d-2)E=(r-2d+4)\widetilde{A}+(d-2)(2\widetilde{A}-E).
\end{aligned}
\]
Thus $X^{[3]}$ is Fano if and only if $r>2d-4$.
As $r=d+1$ for $X=\mathbb{P}^d$ and $r=d$ for
$X=Q^d$, we see that $X^{[3]}$ is Fano if and only if 
$X\cong\mathbb{P}^3,Q^3$ or $\mathbb{P}^4$.
\end{proof}
\begin{remark}\label{contraction3}
    For $d\geq 3$ and $X=\mathbb{P}^d$ or
$Q^d$, as we saw in Step 2 of the above proof, the Stein factorization $\psi$ of the map defined by
$|2\widetilde{A}-E|$ gives the unique nontrivial contraction $\psi$ of $X^{[3]}$ other than $\phi$. This $\psi$ is small birational, because of the reason we describe below.

Let $\mathcal{C}$ be the closed subset of $X^{[3]}$ consisting of \textit{collinear} subschemes, that is, subscheme which is contained in a line in $\mathbb{P}^{d+1}$. Every $Z\in\mathcal{C}$ is contained in a unique line, which by B\'ezout's theorem
$\ell$ is contained in $X$ as $X$ has degree $\leq 2$. Thus we have a map $\mathcal{C}\longrightarrow F_1(X)$
with each fibre isomorphic to
$(\mathbb{P}^1)^{[3]}\cong\mathbb{P}^3$. Since by \cite[Lemma 3.9 (1)]{kawakami2025frobenius} $\dim F_1(X)\leq 2d-2$, we have
$\dim\mathcal{C}\leq 2d+1\leq 3d-2=\dim X^{[3]}-2$. 

For a noncollinear length $3$ subscheme $Z$ of $X$, the map $H^0(\mathbb{P}^{d+1},\mathcal{O}_{\mathbb{P}^{d+1}}(1))
\longrightarrow H^0(Z,\mathcal{O}_Z(1))$
has kernel of codimension $3$ in
$H^0(\mathbb{P}^{d+1},\mathcal{O}_{\mathbb{P}^{d+1}}(1))$,
hence is surjective. Thus the map
\[
H^0(X,\mathcal{O}_X(1))
\longrightarrow H^0(Z,\mathcal{O}_Z(1))
\]
is surjective. This shows that the map
\[
H^0(X^{[3]},A^{[3]})\otimes\mathcal{O}_{X^{[3]}}
\longrightarrow A^{[3]}
\]
is surjective outside
$\mathcal{C}$.
Hence the evaluation map on global sections of
$\det A^{[3]}=\widetilde{A}-E$ is surjective outside
$\mathcal{C}$. Thus $\operatorname{Bs}|\widetilde{A}-E|\subset\mathcal{C}.$ Thus $\operatorname{Bs}|\widetilde{A}-E|$ has codimension $\geq 2$ in $X^{[3]}$.

Now note that an irreducible curve $C$ in
$X^{[3]}$ is contracted by $\psi$  if and only if
$(2\widetilde{A}-E)\cdot C=0$.
In this case $(\widetilde{A}-E)\cdot C<0$, as
$\widetilde{A}\cdot C>0$. So $C\subset\operatorname{Bs}|\widetilde{A}-E|.$
This shows $\psi$ is birational with $\operatorname{Ex}(\psi)\subset \operatorname{Bs}|\widetilde{A}-E|$. Thus $\operatorname{Ex}(\psi)$ has codimension $\geq 2$ in $X^{[3]}$.
\end{remark}
\begin{theorem}\label{Fanosquare}
\begin{enumerate}
    \item[(i)] Let $X$ be a smooth projective threefold.
Then $X^{[2]}$ is Fano if and only if $X$ is one of
the following:
\[
\mathbb{P}^3,\ Q^3,\ V_i\ (2\leq i\leq 5),\
\mathbb{P}^1\times\mathbb{P}^2,\
\mathbb{P}_{\mathbb{P}^2}(T_{\mathbb{P}^2}),\
\operatorname{Bl}_p\mathbb{P}^3,\ (\mathbb{P}^1)^3.
\]
Further, if $X=\mathbb{P}^3$, $Q^3$ or $V_i$
$(2\leq i\leq 5)$, then $\operatorname{Nef}(X^{[2]})$
is generated by $\widetilde{H}$ and $\widetilde{H}-E$,
where $H$ is the ample generator of $\operatorname{Pic}(X)$.
\item[(ii)] If $X$ is a smooth projective variety of dimension $d\geq 4$ such that $X^{[2]}$ is Fano, then either $X\cong \mathbb{P}^2\times \mathbb{P}^2$ or $X$ has Picard rank $1$.
\end{enumerate}
\end{theorem}
\begin{proof}
First we prove the following.

\begin{lemma}\label{Fanogeneral}
Let $X$ be a smooth projective variety of dimension
$d\geq 3$. Suppose $-K_X\sim A+(d-2)H$, where $A$
is ample and $H$ is very ample. Then $X^{[2]}$ is Fano.
Further, if $X$ contains a line with respect to the
projective embedding defined by $H$, then
$\widetilde{H}-E$ is nef but not ample.
\end{lemma}

\begin{proof}
We can assume $X\subseteq\mathbb{P}^N$ and
$H=\mathcal{O}_X(1)$. Let
$\varphi:X^{[2]}\to X^{(2)}$ be the Hilbert--Chow
morphism and
\[
\psi:X^{[2]}\longrightarrow\operatorname{Gr}(2,N+1)
\]
be the map sending a length $2$ subscheme to its
linear span in $\mathbb{P}^N$.
If $\mathcal{U}$ is the tautological vector bundle on
$\operatorname{Gr}(2,N+1)$, we have
$\psi^*(\mathcal{U}^*)\cong H^{[2]}$: to check this we can assume $X=\mathbb{P}^N$, in
which case this follows from the isomorphism
\[
H^0(\ell,\mathcal{O}_\ell(1))
\xrightarrow{\cong}H^0(Z,\mathcal{O}_Z(1))
\]
for every length $2$ subscheme $Z$ of $\mathbb{P}^N$
contained in a line $\ell$.

Thus
\[
\psi^*\mathcal{O}_{\operatorname{Gr}}(1)
\cong\det(H^{[2]})\cong\widetilde{H}-E,
\]
where $\mathcal{O}_{\operatorname{Gr}}(1)=\det \mathcal{U}^*$
is the ample generator of
$\operatorname{Pic}(\operatorname{Gr}(2,N+1))$.
So $\widetilde{H}-E$ is globally generated.
If $X$ contains a line $\ell$, then
$\ell^{[2]}\subset X^{[2]}$ is contracted to a point
by $\psi$, so $\psi$ is not finite, hence
$\widetilde{H}-E$ is not ample.
Finally, note that the map
\[
X^{[2]}\xrightarrow{(\varphi,\psi)}
X^{(2)}\times\operatorname{Gr}(2,N+1)
\]
is injective, hence finite, and
\[
\begin{aligned}
(\varphi,\psi)^*
(\widehat{A}\boxtimes
\mathcal{O}_{\operatorname{Gr}}(d-2))
&\sim\widetilde{A}+(d-2)(\widetilde{H}-E)\sim-\widetilde{K}_X-(d-2)E\sim-K_{X^{[2]}}.
\end{aligned}
\]
As $\widehat{A}$ is ample on $X^{(2)}$ by ampleness
of $A$, we get that $-K_{X^{[2]}}$ is ample.
Thus $X^{[2]}$ is Fano.
\end{proof}

Now we turn to the proof of Theorem~\ref{Fanosquare}.

\medskip
\underline{Step 1:} Suppose $X$ is a smooth projective variety of dimension $d\geq 3$ such that $X^{[2]}$ is Fano.
We prove that if $d\geq 5$ then either $X\cong \mathbb{P}^2\times \mathbb{P}^2$ or $X$ has Picard rank $1$, and if $d=3$, then $X$ is one of the varieties listed in $(i)$.

By the same argument as in Step 1 of
Theorem~\ref{Fano}, we have that $X$ is Fano, with
pseudoindex $\geq d-1$. Now by \cite[Theorem A]{wisniewski1990conjecture} and \cite[Theorem 5.1]{novelli2010rational} we get either $X\cong \mathbb{P}^2\times \mathbb{P}^2$ or $X$ has Picard rank $1$ if $d\geq 5$ by .  

Now assume $d=3$. Note that the big diagonal
in $(\mathbb{P}^1)^{(2)}=\mathbb{P}^2$ is a degree
$2$ discriminant hypersurface.
If $X$ has index different from pseudoindex, then by
\cite[Corollary 3.4]{casagrande2008picard}, we have
$X\cong\mathbb{P}^1\times\mathbb{P}^2$.
Otherwise, $X$ has index $\geq 2$, and hence by
the classification of Fano threefolds (see \cite{belmansfanography}), either
$X\cong V_1$ or $X$ is one of the varieties listed
in the theorem.

It remains to exclude $V_1$. So suppose $X=V_1$.
We want to get a contradiction. Let $H$ be the ample generator of $\operatorname{Pic}(X)$,
so $-K_X\sim 2H$.
There is an elliptic curve $C$ in $X$ with $H\cdot C=1$,
see \cite[Example 4.2]{prokhorov2025fano}.
Let $\pi:C\to\mathbb{P}^1$ be a degree $2$ map.
Taking fibres of $\pi$ gives a nonconstant map
$j:\mathbb{P}^1\to X^{[2]}$ by the universal property
of $X^{[2]}$, and by cohomology and base change, $j^*(L^{[2]})\cong\pi_*(L|_C)$
for all $L\in\operatorname{Pic}(X)$.
Thus, by Riemann--Roch, as $\operatorname{det} (L^{[2]})=\widetilde{L}-E$, we have 
\[
\deg j^*(\widetilde{L}-E)
=\deg j^*(L^{[2]})
=\chi(C,L|_C)-2
=L\cdot C-2
\]
for all $L\in\operatorname{Pic}(X)$.
As $-K_{X^{[2]}}\sim 2\widetilde{H}-E$, we have $\deg j^*(-K_{X^{[2]}})=2H\cdot C-2=0.$
This shows that $-K_{X^{[2]}}$ is not ample.

\underline{Step 2:} Suppose $X$ is one of the varieties
listed in $(i)$.
If $X=\mathbb{P}^1\times\mathbb{P}^2$, we have $K_X^{-1}=\mathcal{O}(2,3)
\cong\mathcal{O}(1,1)\otimes\mathcal{O}(1,2).$
In all other cases, except $X=V_2$, we can write
$-K_X\sim rH$ for some very ample $H$ and $r\geq 2$.
Thus by Lemma~\ref{Fanogeneral}, $X^{[2]}$ is Fano.
The last statement of the theorem also follows for
$X\neq V_2$ by Lemma~\ref{Fanogeneral}, as
$\mathbb{P}^3$, $Q^3$ and $V_i$ $(3\leq i\leq 5)$
contain lines.

Now suppose $X=V_2$. So there is a double cover
$\pi:X\to\mathbb{P}^3$ branched along a smooth quartic
$Q$, and the ample generator $H$ of $\operatorname{Pic}(X)$
is $\pi^*\mathcal{O}_{\mathbb{P}^3}(1)$. Also,
$\pi_*\mathcal{O}_X\cong
\mathcal{O}_{\mathbb{P}^3}\oplus
\mathcal{O}_{\mathbb{P}^3}(-2)$.
As in the exclusion of $V_1$ in Step 1, we have a
nonconstant map $j:\mathbb{P}^3\to X^{[2]}$ with
\[
j^*(H^{[2]})\cong\pi_*H
\cong\mathcal{O}_{\mathbb{P}^3}(1)\otimes
\pi_*\mathcal{O}_X
\cong\mathcal{O}_{\mathbb{P}^3}(1)\oplus
\mathcal{O}_{\mathbb{P}^3}(-1).
\]
Thus
\begin{equation}\label{V2restriction}
j^*(\widetilde{H}-E)
\cong\det j^*(H^{[2]})
\cong\mathcal{O}_{\mathbb{P}^3}.
\end{equation}
Further, for $Z\notin\operatorname{im}j$, the map $H^0(\mathbb{P}^3,\mathcal{O}_{\mathbb{P}^3}(1))
\longrightarrow H^0(Z,H|_Z)$
has kernel of codimension $2$ in
$H^0(\mathbb{P}^3,\mathcal{O}_{\mathbb{P}^3}(1))$,
hence is surjective.
By the same argument as at the end of Remark \ref{contraction3},
we have $\operatorname{Bs}|\widetilde{H}-E|
\subseteq\operatorname{im}j.$
Together with \eqref{V2restriction}, this shows that
$\widetilde{H}-E$ is nef but not ample. This proves the last statement of the theorem.

Finally, as $-K_X\sim 2H$, we have
\[
-K_{X^{[2]}}\sim 2\widetilde{H}-E
=\widetilde{H}+(\widetilde{H}-E).
\]
Once the nefness of $\widetilde{H}-E$ is established,
it follows that $-K_{X^{[2]}}$ is ample.
Thus $X^{[2]}$ is Fano.
\end{proof}

\begin{remark}\label{contraction2}
When $X$ is a threefold with $X^{[2]}$ Fano and $\rho(X^{[2]})=2$, that is, $X=\mathbb{P}^3$, $Q^3$ or $V_i$ $(2\leq i\leq 5)$, we describe
the elementary contraction $\psi_1$ of $X^{[2]}$ other than the
Hilbert--Chow morphism, similar to Remark \ref{contraction3}.

For any $d\geq 2$, $(\mathbb{P}^d)^{[2]}$ is the
projectivization of the symmetric square of the
tautological bundle on $\operatorname{Gr}(2,d+1)$.
This can be deduced from the map $\psi$ in
Lemma~\ref{Fanogeneral}, see also \cite[Lemma 1.8(i), Theorem 3.2]{skjelnes2020smooth}.
For $d\geq 3$ and $X=Q^d$, let $H=\mathcal{O}_X(1)$.
The map $\psi$ in the proof of Lemma~\ref{Fanogeneral}
is birational onto $\operatorname{Gr}(2,d+2)$ with
fundamental locus the orthogonal Grassmannian
$\operatorname{OGr}(2,d+2)$ parametrizing lines in $Q^d$.
Now using \cite[Theorem 1.1]{ein1989some}, one sees
that $X^{[2]}$ is the blow-up of $\operatorname{Gr}(2,d+2)$
along $\operatorname{OGr}(2,d+2)$.

For $X=V_i$ $(3\leq i\leq 5)$, note that $\psi_1$
is the contraction part of the Stein factorization of
the map $\psi$ in the proof of Lemma~\ref{Fanogeneral}.
Thus $\psi_1$ is birational with
$\operatorname{Ex}(\psi_1)$ a $\mathbb{P}^2$-bundle
over $F_1(X)$.
By \cite[Proposition 2.2.8]{kuznetsov2018hilbert}, $F_1(X)$ is a surface.
Thus $\dim\operatorname{Ex}(\psi_1)=4$, showing that
$\psi_1$ is small birational.

For $X=V_2$, let $\pi:X\to \mathbb{P}^3$ and $Q$ be as in Step 2 of the proof of
Theorem~\ref{Fanosquare}. 
Let $x,y\in X$ be general and $\ell\subset\mathbb{P}^3$
be the line joining $\pi(x)$ and $\pi(y)$.
Then $C:=\pi^{-1}(\ell)$ is the double cover of $\ell$
branched at the $4$ points of $\ell\cap Q$, so $C$ is
an elliptic curve.
Let $u:C\to\mathbb{P}^1$ be the map defined by the
linear system $|x+y|$, so $u$ is a double cover with
$u(x)=u(y)$.
As in the exclusion of $V_1$ in Step 1 of the proof of
Theorem~\ref{Fanosquare}, we get a
nonconstant map $i:\mathbb{P}^1\to X^{[2]}$ with $\deg i^*(\widetilde{H}-E)=H\cdot C-2=0.$ Thus $\operatorname{im} i$ is contracted by $\psi_1$. So there is a positive-dimensional
fibre of $\psi_1$ through a general point of $X^{[2]}$.
Thus $\psi_1$ is of fibre type.
\end{remark}
\begin{remark}
    By Lemma \ref{Fanogeneral}, $(\mathbb{P}^2\times \mathbb{P}^2)^{[2]}$ is Fano. Using Lemma \ref{Fanogeneral}, one can give several examples of smooth projective varieties $X$ of dimension $d\geq 4$ and Picard rank $1$ such that $X^{[2]}$ is Fano. Indeed, one can take $X$ to be a smooth hypersurface of degree $\leq 3$ in $\mathbb{P}^{d+1}$, or a smooth complete intersection of two quadrics in $\mathbb{P}^{d+2}$.
\end{remark}
\section{Proof of Theorem \ref{A} when $h^1(X,\mathcal{O}_X)>0$}

In this section, we assume $h^1(X,\mathcal{O}_X)>0$ and
prove Theorem \ref{A}. Let $\operatorname{Alb}(X)$ be the
Albanese variety of $X$, and
\[
X\xrightarrow{u}Y\longrightarrow\operatorname{Alb}(X)
\]
be the Stein factorization of the Albanese map of $X$,
after choosing a base point. Thus $u$ is a contraction,
$\dim Y>0$, and $Y$ has a finite map to an abelian variety. For $y\in Y$, we denote $u^{-1}(y)_{\mathrm{red}}$
by $X_y$.

Let $\sigma\in\operatorname{Aut}(X^{[n]})$, 
$\varphi:X^{[n]}\to X^{(n)}$ be the Hilbert--Chow map, $B$ the big diagonal in $X^{[n]}$ and $u_n:X^{(n)}\to Y^{(n)}$ the map induced by $u$.
Our goal is to show that $\sigma(B)=B$.
We consider two cases separately.

\underline{Case 1: $\dim Y=1$.}

Let $Y=C$, a smooth projective curve. In this case,
almost the entire argument of \cite[Section 3]{sarkar2026preservation} works to prove
Theorem \ref{A}. We indicate the modifications needed.

Let $S\subset C$ be the finite set of points over
which the reduced fibre of $u$ is not smooth. Let $h=u_n\circ\varphi:X^{[n]}\to C^{(n)}$.
The same proof as that of \cite[Claim 3.1]{sarkar2026preservation}, with ``dimension''
replaced by ``$\frac{1}{d-1}\times\text{dimension}$''
everywhere, shows that $h$ and $u_n$ are flat contractions.
The statement and proof of \cite[Claim 3.2]{sarkar2026preservation} are valid.

We define $\Delta_0,h_1,h_2$ as in the proof.
We prove a more detailed version of \cite[Claim 3.3]{sarkar2026preservation}.

\begin{manualclaim}{3.3$^{\prime}$}\label{detailed}
Let $[D]=[2c+\sum_{i=3}^n c_i]\in\Delta_0$ be general.
Then the following holds.
\begin{enumerate}
    \item[(i)]
   $\left(h_1^{-1}([D]),
    (h_1^{-1}([D])\cap h_2^{-1}([D]))_{\mathrm{red}}\right)\cong
    \left(
    \mathbb{P}_{X_c}(\Omega_X|_{X_c})\times
    \prod_{i=3}^n X_{c_i},
    \mathbb{P}_{X_c}(\Omega_{X_c})\times
    \prod_{i=3}^n X_{c_i}
    \right).$

    \item[(ii)] $\left(h_2^{-1}([D]),
    (h_1^{-1}([D])\cap h_2^{-1}([D]))_{\mathrm{red}}\right)\cong
    \left(
    X_c^{[2]}\times\prod_{i=3}^n X_{c_i},
    B_{X_c}\times\prod_{i=3}^n X_{c_i}
    \right).$
\end{enumerate}
Here $B_{X_c}\subset X_c^{[2]}$ is the big diagonal, and
$\mathbb{P}_{X_c}(\Omega_{X_c})\hookrightarrow
\mathbb{P}_{X_c}(\Omega_X|_{X_c})$ is induced by the
natural surjection
$\Omega_X|_{X_c}\to\Omega_{X_c}$.
\end{manualclaim}

\begin{proof}
As in the proof of \cite[Claim 3.3]{sarkar2026preservation}, define embeddings
\[
X_c^{[2]}\times\prod_{i=3}^n X_{c_i}
\xhookrightarrow{j_1}X^{[n]},\quad
\mathbb{P}_{X_c}(\Omega_X|_{X_c})\times
\prod_{i=3}^n X_{c_i}
\xhookrightarrow{j_2}X^{[n]}.
\]
The rest of the proof is valid with $X_c^{(2)}$ replaced
by $X_c^{[2]}$ and ``dimension'' replaced by
``$\frac{1}{d-1}\times\text{dimension}$'' everywhere.
The extra content of Claim~\ref{detailed} follows from
the observation
\[
j_1^{-1}(\operatorname{im}j_2)_{red}
=B_{X_c}\times\prod_{i=3}^n X_{c_i},\quad
j_2^{-1}(\operatorname{im}j_1)_{red}
=\mathbb{P}_{X_c}(\Omega_{X_c})\times
\prod_{i=3}^n X_{c_i}.
\]
\end{proof}

Proof of \cite[Proposition 3.4]{sarkar2026preservation} also works with the following
modification: we get $c_1(N|_{G_D})=\sum_{i=1}^n p_i^*(\eta|_{X_{c_i}}),$
and $c_1(N|_{G_D})^{r+1}=0$
for some $r\leq n-1$, as in the proof.
Now by the K\"unneth theorem, we get $\prod_{i=1}^{r+1}p_i^*(\eta|_{X_{c_i}})=0,$
thus $\bigotimes_{i=1}^{r+1}(\eta|_{X_{c_i}})=0$
in $\bigotimes_{i=1}^{r+1}H^2(X_{c_i}).$
Thus $\eta|_{X_{c_i}}=0$ in $H^2(X_{c_i})$ for some
$i\leq r+1$, say $i=1$.
Since $u$ is topologically a fibre bundle over the points
in $C$ over which $u$ is smooth by Ehresmann's fibration
theorem, this shows that $\eta|_{X_{c_i}}=0$ for all $i$.
Thus $c_1(N|_{G_D})=0.$

The statement and proof of \cite[Claim 3.5]{sarkar2026preservation} work as it is, with one small change in the proof: one looks at the points of $C^{(n)}$ over which the reduced fibre of $h$ is singular.
Now assume $\sigma(B)\neq B$. We want to get a contradiction.
As in the proof, and using Claim \ref{detailed}, we get
\[
\left(
    \mathbb{P}_{X_c}(\Omega_X|_{X_c})\times
    \prod_{i=3}^n X_{c_i},
    \mathbb{P}_{X_c}(\Omega_{X_c})\times
    \prod_{i=3}^n X_{c_i}
    \right)\cong \left(
    X_{c'}^{[2]}\times\prod_{i=3}^n X_{c'_i},
    B_{X_{c'}}\times\prod_{i=3}^n X_{c'_i}
    \right)
\]

Since as a Cartier divisor, $B_{X_{c'}}$ is divisible
by $2$ in $\operatorname{Pic}(X_{c'}^{[2]})$, we see that
$B_{X_{c'}}\times\prod_{i=3}^n X_{c_i'}$ is divisible
by $2$ in
$\operatorname{Pic}(X_{c'}^{[2]}\times
\prod_{i=3}^n X_{c_i'})$.
Thus we would get a contradiction if we show that $G:=\mathbb{P}_{X_c}(\Omega_{X_c})\times
\prod_{i=3}^n X_{c_i}$
is not divisible by $2$ in $\operatorname{Pic}(Y)$, where $Y:=\mathbb{P}_{X_c}(\Omega_X|_{X_c})\times
\prod_{i=3}^n X_{c_i}.$
This follows since $G\cdot\ell=1$ for $\ell$ a line
in a fibre of the projection $Y\longrightarrow X_c\times\prod_{i=3}^n X_{c_i}.$

\underline{Case 2: $\dim Y\geq 2$.}

By Lemma~\ref{Voisin}, there is a morphism
$f:X^{(n)}\to Y^{(n)}$ making the following diagram
commute:
\begin{equation}\label{eq:Voisin-diagram}
\begin{tikzcd}
X^{[n]} \arrow[r,"\sigma"] \arrow[d,"\varphi"']
& X^{[n]} \arrow[d,"\varphi"]
\arrow[dl,"\varphi\circ\sigma^{-1}"']\\
X^{(n)} \arrow[dr,"f"']
& X^{(n)} \arrow[d,"u_n"]\\
& Y^{(n)}
\end{tikzcd}
\end{equation}

Let $T\subset Y^{(n)}$ be the big diagonal. Thus
$\varphi(B)\subseteq u_n^{-1}(T)$, and $u_n^{-1}(T)$
has codimension $\geq 2$ in $X^{(n)}$ by
Lemma~\ref{fibreproduct}.

Suppose $B':=\sigma(B)\neq B$. We want to get a
contradiction. As in the proof of
Lemma~\ref{fibreproduct}, Let $S\subset Y$ be the finite set of points $y\in Y$
with $\dim u^{-1}(y)\geq d-1$.

\begin{claim}\label{claim:G}
We have the following.
\begin{enumerate}
    \item[(i)] There is $s\in S$ and an irreducible
    component $G$ of $u^{-1}(s)$ of dimension $d-1$,
    such that $\varphi(B')=G+X^{(n-1)}$.

    \item[(ii)] If $C$ is an irreducible curve in
    $X^{[n]}$ contracted by $\varphi$, then
    $B\cdot\sigma(C)=0$.
\end{enumerate}
\end{claim}

\begin{proof}
First note that
$f(\varphi(B))\not\subset T$: indeed, otherwise
$\varphi(B')\subseteq u_n^{-1}(T)$, but $u_n^{-1}(T)$
has codimension $\geq 2$ in $X^{(n)}$, whereas
$\varphi(B')$ is a prime divisor in $X^{(n)}$ as
$B'\neq B$.

Now let $[D]\in\varphi(B)$ be general. So
$f([D])=[\sum_{i=1}^n y_i]$ for distinct points
$y_i\in Y$. So $\varphi\sigma(F)\subseteq
u_n^{-1}\left(\left[\sum_{i=1}^n y_i\right]\right)$
is disjoint from $\varphi(B)$, where $F=\varphi^{-1}([D])\cong\mathbb{P}^{d-1}$.
Thus $\sigma(F)\cap B=\emptyset$.
So $B\cdot\sigma(C)=0$ for all irreducible curves
$C$ contained in $F$. Since $\varphi$ has relative Picard rank $1$, this proves $(ii)$. 

We can identify
\[
u_n^{-1}\left(\left[\sum_{i=1}^n y_i\right]\right)_{\mathrm{red}}
=\prod_{i=1}^n X_{y_i},
\] and it is disjoint from $\varphi(B)$. So
\[
\mathbb{P}^{d-1}\cong F\cong \varphi\sigma(F)\subseteq \prod_{i=1}^n X_{y_i}.
\]
Thus the projection
$\varphi\sigma(F)\to X_{y_i}$ is nonconstant for
some $i$, say $i=1$.
Since $\varphi\sigma(F)\cong\mathbb{P}^{d-1}$,
this forces $\dim X_{y_1}\geq d-1$, hence $y_1\in S$.

Thus we have shown
\[
\varphi\sigma(F)\subseteq u_n^{-1}(S+Y^{(n-1)})
=u^{-1}(S)+X^{(n-1)},
\]
whenever $[D]\in\varphi(B)$ is general and
$F=\varphi^{-1}([D])$.
This forces $\varphi\sigma(B)\subseteq u^{-1}(S)+X^{(n-1)}.$
Thus $\varphi(B')$ is a prime divisor contained in
$u^{-1}(S)+X^{(n-1)}$.
This proves $(i)$, as $S$ is finite.
\end{proof}

\begin{claim}\label{density}
Let $a,b,x_2,\ldots,x_n\in X$ be distinct with $a,b\in G$.
Then we have
\begin{equation}\label{eq:density}
\varphi\sigma^{-1}\left(\widetilde{\left[a+\sum_{i=2}^n x_i\right]}\right)
=
\varphi\sigma^{-1}\left(\widetilde{\left[b+\sum_{i=2}^n x_i\right]}\right).
\end{equation}
\end{claim}

\begin{proof}
We assume $(a,b,x_2,\ldots,x_n)\in G^2\times X^{n-1}$
general and show \eqref{eq:density}.
This suffices to prove the claim by continuity.

Thus, $\left[a+\sum_{i=2}^n x_i\right]\in G+X^{(n-1)}$
is general. So by Claim~\ref{claim:G}$(i)$,
$\widetilde{\left[a+\sum_{i=2}^n x_i\right]}\in B'$
is general. Thus,
\[
[D_a]:=\varphi\sigma^{-1}
\left(\widetilde{\left[a+\sum_{i=2}^n x_i\right]}\right)
\]
is general in $\varphi(B)$.
Let $F_a:=\varphi^{-1}([D_a])\cong\mathbb{P}^{d-1}$. Similarly define $[D_b]$ and $F_b$.

As $u(a)=s$, the diagram \eqref{eq:Voisin-diagram} shows
\[
f([D_a])=\left[s+\sum_{i=2}^n u(x_i)\right].
\]

As the $x_i$'s are general, so the $u(x_i)$'s are also general
in $Y$. Thus, $s$ and the $u(x_i)$'s are distinct, and $\dim X_{u(x_i)}=\dim X-\dim Y\leq d-2.$
Thus
\begin{equation}\label{eq:density-fibre}
\varphi\sigma(F_a)\subseteq
u_n^{-1}\left(\left[s+\sum_{i=2}^n u(x_i)\right]\right)
=X_s+\sum_{i=2}^n X_{u(x_i)}.
\end{equation}
By Claim~\ref{claim:G}$(i)$ and \eqref{eq:density-fibre},
\[
\varphi\sigma(F_a)\subseteq G+\sum_{i=2}^n X_{u(x_i)}.
\]
As $G$ and the $X_{u(x_i)}$'s are pairwise disjoint,
we can identify
\[
G+\sum_{i=2}^n X_{u(x_i)}
= G\times\prod_{i=2}^n X_{u(x_i)}.
\]
Also, $\mathbb{P}^{d-1}\cong F_a\cong\varphi\sigma(F_a)$,
as $\varphi\sigma(F_a)$ is disjoint from $\varphi(B)$. Since $\dim X_{u(x_i)}\leq d-2$ for all $i$, all the
projections
$\varphi\sigma(F_a)\to X_{u(x_i)}$ are constant.
Thus, the projection $\varphi\sigma(F_a)\longrightarrow
\prod_{i=2}^n X_{u(x_i)}$
is constant.
As $\left[a+\sum_{i=2}^n x_i\right]\in\varphi\sigma(F_a)$,
we thus obtain
\[
\varphi\sigma(F_a)\subseteq G+\sum_{i=2}^n x_i.
\]
Both sides of this inclusion are irreducible of dimension
$d-1$, thus $\varphi\sigma(F_a)=G+\sum_{i=2}^n x_i.$

Similarly, we get
$\varphi\sigma(F_b)=G+\sum_{i=2}^n x_i$.
Thus
\[
\sigma(F_a)=\sigma(F_b)
=\widetilde{G+\sum_{i=2}^n x_i},
\]
as $G+\sum_{i=2}^n x_i$ is disjoint from $\varphi(B)$.
As $\sigma$ is an isomorphism, this gives $F_a=F_b$.
Thus $[D_a]=[D_b]$, proving \eqref{eq:density}.
\end{proof}

Now we are ready to get a contradiction.
Fix an irreducible curve $C\subset G$ and $x_2\in C$.
Choose $x_3,\ldots,x_n\in X$ general.
So $C+\sum_{i=2}^n x_i$ is an irreducible curve in
$X^{(n)}$ intersecting $\varphi(B)$ but not contained
in $\varphi(B)$. Thus its strict transform $C'$ in
$X^{[n]}$ intersects $B$ but is not contained in $B$. Hence $B\cdot C'>0$.
Moreover, by Claim~\ref{density}, $\varphi\sigma^{-1}(C')$
is a point, thus $\sigma^{-1}(C')$ is contracted by
$\varphi$. By Claim~\ref{claim:G}$(ii)$, $B\cdot C'=0$,
a contradiction.

\section{Proof of Theorem \ref{A} when $h^1(X,\mathcal{O}_X)=0$}

In this section, we assume $h^1(X,\mathcal{O}_X)=0$ and prove Theorem~\ref{A}. Let $\varphi:X^{[n]}\to X^{(n)}$ be the Hilbert--Chow morphism, $B$ the big diagonal in $X^{[n]}$ and $q:X^n\to X^{(n)}$ the quotient map. Also, let $p_i:X^n\to X$ be the projections for $1\leq i\leq n$. Suppose $\sigma$ is an automorphism of $X^{[n]}$ such that $B':=\sigma^{-1}(B)\neq B.$
We want to get a contradiction. 

If $\sigma^*$ on $N^1(X^{[n]})_{\mathbb{Q}}$ preserves the hyperplane
$\varphi^*(N^1(X^{(n)}))_{\mathbb{Q}}$, then any curve on $X^{[n]}$ contracted by $\varphi$ would be contracted by $\varphi\circ\sigma$. Thus $\sigma$ would descend to an automorphism of $X^{(n)}$, hence $\sigma(B)=B$, a contradiction.

Thus $\sigma^*(\varphi^*N^1(X^{(n)})_{\mathbb{Q}})$ and
$\varphi^*N^1(X^{(n)})_{\mathbb{Q}}$ are distinct hyperplanes in
$N^1(X^{[n]})_{\mathbb{Q}}$, hence their intersection has dimension
$\rho(X)-1$. This intersection is the image of a subspace $W$ of
$N^1(X)_{\mathbb{Q}}$ under the natural injection $N^1(X)_{\mathbb{Q}}\hookrightarrow N^1(X^{[n]})_{\mathbb{Q}}.$

Note that by \eqref{Pic decomposition}, there is $L\in\operatorname{Pic}(X)$
and $a\in\mathbb{Z}$ such that
\begin{equation}\label{sigmaEL}
\sigma^*E\sim\widetilde{L}-aE.
\end{equation}

\begin{proposition}\label{prop:CLa}
We have $c_1(L)\cdot\alpha=0$ in $H^4(X)$ for all
$\alpha\in W$.
\end{proposition}
\begin{proof}
Suppose there is $\alpha\in W$ with $c_1(L)\alpha\neq 0$.
We want to get a contradiction. Let $s$ be the largest positive integer such that
$c_1(L)\alpha^s\neq 0$. By definition of $W$,
$\widetilde{\alpha}=\sigma^*\widetilde{\beta}$ for some
$\beta\in N^1(X)_{\mathbb{Q}}$. So by Lemma~\ref{lem:first},
$\alpha$ and $\beta$ have the same nilpotency index $k+1$
for some $k\in\mathbb{N}$, and
\begin{equation}\label{eq:delta-vanishing}
\delta\widetilde{\alpha}^{(n-1)k+s}
=\delta\widetilde{\beta}^{(n-1)k+s}=0
\quad\text{in }H^*(X^{[n]}).
\end{equation}
Thus
$\sigma^*(\delta)\sigma^*(\widetilde{\beta})^{(n-1)k+s}=0$,
hence by \eqref{sigmaEL},
\[
(c_1(\widetilde{L})-a\delta)
\widetilde{\alpha}^{(n-1)k+s}=0.
\]
Again using \eqref{eq:delta-vanishing}, we have
\[
0=c_1(\widetilde{L})\widetilde{\alpha}^{(n-1)k+s}
=\varphi^*\left(c_1(\widehat{L})
\widehat{\alpha}^{(n-1)k+s}\right).
\]
Thus $c_1(\widehat{L})\widehat{\alpha}^{(n-1)k+s}=0$,
as $\varphi^*$ is injective on $H^*$. Applying $q^*$,
we have
\begin{equation}\label{eq:CL-alpha}
\left(\sum_{i=1}^n p_i^*c_1(L)\right)
\left(\sum_{i=1}^n p_i^*\alpha\right)^{(n-1)k+s}
=0
\quad\text{in }H^*(X^n).
\end{equation}

For $n=2$, \eqref{eq:CL-alpha} gives
\[
p_1^*(c_1(L)\alpha^s)p_2^*(\alpha^k)
+p_1^*(\alpha^k)p_2^*(c_1(L)\alpha^s)=0.
\]
Thus by the K\"unneth theorem,
\[
c_1(L)\alpha^s\otimes\alpha^k
+\alpha^k\otimes c_1(L)\alpha^s=0
\]
in $H^*(X)\otimes_{\mathbb{Q}}H^*(X)$.
But this is impossible as $c_1(L)\alpha^s$ and $\alpha^k$ are both nonzero, a contraction.

For $n=3$, \eqref{eq:CL-alpha} gives
\[
\begin{aligned}
&p_1^*(c_1(L)\alpha^s)p_2^*(\alpha^k)p_3^*(\alpha^k)+p_1^*(\alpha^k)p_2^*(c_1(L)\alpha^s)p_3^*(\alpha^k)+p_1^*(\alpha^k)p_2^*(\alpha^k)p_3^*(c_1(L)\alpha^s)=0.
\end{aligned}
\]
Now we get a contradiction similarly as in the $n=2$ case.
\end{proof}

\begin{proposition}\label{baselocus}
We have the following.
\begin{enumerate}
    \item[(i)] $\operatorname{Bs}|2L|$ is finite.

    \item[(ii)] The morphism
    \[
    U:=X\setminus\operatorname{Bs}|2L|
    \xrightarrow{\psi}\mathbb{P}(H^0(X,2L))
    \]
    defined by $|2L|$ is quasi-finite.
\end{enumerate}
\end{proposition}
\begin{proof}
By \eqref{sigmaEL}, $B'\sim 2\widetilde{L}-2aE\sim 2\widetilde{L}-aB$.
Thus $\varphi(B')\sim 2\widehat{L}$, hence $\varphi(B')$ is effective Cartier. So, $T:=q^{-1}(\varphi(B'))$ is an effective Cartier divisor
on $X^n$, and $T\sim(2L)^{\boxtimes n}$. As $q$ is \'etale in codimension $1$, so $T$ is
generically reduced, hence reduced.
Pulling back a defining equation of $\varphi(B')$ in
$H^0(X^{(n)},2\widehat{L})$ to $X^n$, we obtain an
$\mathfrak{S}_n$-invariant section
\[
s\in H^0(X^n,(2L)^{\boxtimes n})
=H^0(X,2L)^{\otimes n},
\]
which is a defining equation of $T$.

\begin{claim}\label{singular}
We have the following.
\begin{enumerate}
    \item[(i)] If $n=2$, then $\operatorname{Sing}(T)
    \subseteq\Delta_X$.

    \item[(ii)] Suppose $n=3$, and let $x,y,z\in X$ be
    distinct. Define subvarieties $S_1,S_2,S_3$ of $X^3$ by
\[
S_1=X\times\{y\}\times\{z\},\quad
S_2=\{x\}\times X\times\{z\},\quad
S_3=\{x\}\times\{y\}\times X.
\] Then $S_1\cup S_2\cup S_3\not\subseteq\operatorname{Sing}(T).$
\end{enumerate}
\end{claim}
\begin{proof}
\underline{$(i):$} Suppose $T$ is singular at $(x,y)$ for some $x\neq y$. As $q$ is \'etale at $(x,y)$ and $\varphi$ is an
isomorphism over $[x+y]\in X^{(2)}$, we get that $B'$
is singular at $\widetilde{[x+y]}\in X^{[2]}$. Thus $B$ is singular at
$\sigma(\widetilde{[x+y]})$.
But $B$ is smooth, a contradiction.

\underline{$(ii):$} Suppose $S_1\cup S_2\cup S_3\subseteq\operatorname{Sing}(T).$ As $q$ is \'etale near $(x,y,z)$, the containment
\[
q(S_1)\cup q(S_2)\cup q(S_3)
\subseteq\operatorname{Sing}(\varphi(B'))
\]
holds in a neighbourhood of $[x+y+z]$, hence holds everywhere.
Further, as
\[
\sum_{i=1}^3 T_{(x,y,z)}S_i=T_{(x,y,z)}X^3,
\]
we have
\[
\sum_{i=1}^3 T_{[x+y+z]}q(S_i)=T_{[x+y+z]}(X^{(3)}).
\]
 As $q(S_i)\cong X$ are smooth
and $\varphi$ is an isomorphism over $[x+y+z]$, we get
$\widetilde{q(S_i)}$ contains $w$ and is smooth at $w$,
where $w=\widetilde{[x+y+z]}$. Also,
\[
\widetilde{q(S_1)}\cup\widetilde{q(S_2)}\cup\widetilde{q(S_3)}
\subseteq\operatorname{Sing}(B')
\]
and
\[
\sum_{i=1}^3 T_w\widetilde{q(S_i)}=T_w(X^{[3]}).
\]
Thus
\[
\sigma(\widetilde{q(S_1)})\cup\sigma(\widetilde{q(S_2)})
\cup\sigma(\widetilde{q(S_3)})
\subseteq\operatorname{Sing}(B)= P_X,
\] where the last equality follows from Corollary \ref{Sing B}.
Also,
\[
\sum_{i=1}^3 T_{\sigma(w)}(\sigma(\widetilde{q(S_i)})
=T_{\sigma(w)}(X^{[3]}).
\]
As each $\sigma(\widetilde{q(S_i)})$ is smooth at $\sigma(w)$,
Corollary~\ref{tansum} gives a contradiction.
\end{proof}
Now we are ready to complete the proof.

\underline{$(i):$} First suppose $n=2$. We claim that
$|\operatorname{Bs}|2L||\leq 1$.
Indeed, if $\operatorname{Bs}|2L|$ has two distinct points
$x$ and $y$, then $s$ vanishes at $(x,y)\in X^2$ with
multiplicity at least $2$, thus $T$ is singular at $(x,y)$, which contradicts Claim \ref{singular} $(i)$.

Now suppose $n=3$. We claim that
$|\operatorname{Bs}|2L||\leq 2$.
Suppose not, say $x,y,z$ are distinct points in
$\operatorname{Bs}|2L|$. Define $S_1, S_2$ and $S_3$ as in Claim \ref{singular} $(ii)$.
Note that at any point of $S_1\cup S_2\cup S_3$,
$s$ vanishes with multiplicity at least $2$.
Thus $S_1\cup S_2\cup S_3\subseteq\operatorname{Sing}(T)$, which contradicts Claim \ref{singular} $(ii)$.\

\underline{$(ii):$} First we show $\Delta\subseteq T$. Note that $\operatorname{Bs}|2L|$
does not contain any irreducible curve by $(i)$.
Thus $L$ is nef.
If $\ell$ is a general line in a general fibre
($\cong\mathbb{P}^{d-1}$) of $\varphi:B\to\varphi(B)$,
then $E\cdot\ell=-1$. Thus $E$, and hence
$\sigma^*E$ is not nef. So by \eqref{sigmaEL}, $a\neq 0$.

Also by \eqref{sigmaEL}, $B'\cdot\ell=2a$.
As $B'\neq B$, we have
$\ell\not\subseteq B'$. Thus $B'\cdot\ell\geq 0$.
This shows $a>0$, and $B'\cap\ell\neq\emptyset$.
So $B'$ intersects a general fibre of
$\varphi:B\to\varphi(B)$, thus
$\varphi(B)\subseteq\varphi(B')$.
Hence $T\supseteq q^{-1}(\varphi(B))=\Delta.$

Now suppose $n=2$. So by Claim~\ref{singular} $(i)$,
$\operatorname{Sing}(T)\subseteq\Delta$.
Now Lemma~\ref{algebraic} shows that $\psi$ is injective,
hence we are done.

Now suppose $n=3$. We in fact show that each fibre of
$\psi$ has $\leq2$ points. Suppose not, say
$\psi(x)=\psi(y)=\psi(z)$ for $x,y,z$ distinct.
Define $S_1,S_2,S_3$ as in Claim~\ref{singular} $(ii)$.
By Lemma~\ref{algebraic}, we have
$S_3\subseteq\operatorname{Sing}(T)$. Thus $S_1\cup S_2\cup S_3\subseteq\operatorname{Sing}(T)$
by symmetry. This contradicts Claim~\ref{singular} $(ii)$.
\end{proof}
By Lemma~\ref{seshadri} and Proposition \ref{baselocus}, $L$ is ample. Now Hard Lefschetz theorem and Proposition~\ref{prop:CLa} forces $W=0$. Thus $\rho(X)=1$.

Let $h$ be the ample generator of $N^1(X)$.
Since $\varphi$ and $\varphi\circ\sigma$ are contractions
of the two rays of $\overline{\operatorname{NE}}(X^{[n]})$
and both are $K_{X^{[n]}}$-negative contractions, we see
that $X^{[n]}$ is Fano.
If $n=3$, one of the contractions is small birational
by Remark~\ref{contraction3}, a contradiction as both
$\varphi$ and $\varphi\circ\sigma$ are divisorial.
So $n=2$. If $d=3$, by Theorem~\ref{Fanosquare} $\widetilde{h}$ and $\widetilde{h}-\delta$ are the primitive generators of the two rays of $\operatorname{Nef}(X^{[2]})$. Clearly $\varphi^*N^1(X^{(2)})_{\mathbb{Q}}$ is the line generated by $\widetilde{h}$, so must be mapped to a different line by $\sigma^*$. Thus $\sigma^*(\widetilde{h})=\widetilde{h}-\delta$ and
$\sigma^*(\widetilde{h}-\delta)=\widetilde{h}$.
Thus $\sigma^*(\delta)=-\delta$, hence
$\sigma^*(B)\equiv-B$.
This is impossible as $B$ is effective.
So $d\geq 4$.

 Since $\widetilde{h}$ and $\delta$ form a basis of
$N^1(X^{[n]})$ by \eqref{Pic decomposition}, there is
\[
A=
\begin{pmatrix}
a & -b\\
c & -e
\end{pmatrix}
\in\operatorname{GL}_2(\mathbb{Z})
\]
with
\[
\sigma^*
\begin{pmatrix}
\widetilde{h}\\
\delta
\end{pmatrix}
=
A
\begin{pmatrix}
\widetilde{h}\\
\delta
\end{pmatrix}.
\]

As $\sigma^*\widetilde{h}$ and $\widetilde{h}$ span the two rays of
$\operatorname{Nef}(X^{[n]})$ and $\widetilde{h}\equiv_\varphi 0$,
we get that $\sigma^*\widetilde{h}$ is $\varphi$-ample.
Thus $-b\delta$ is $\varphi$-ample. Since $-\delta$ is
$\varphi$-ample  by \eqref{E|B0}, we get $b>0$.
Note that $a\widetilde{h}=\sigma^*\widetilde{h}+b\delta$
is a nonzero element of $\overline{\operatorname{Eff}}(X^{[n]})$,
thus $a>0$. Also, as $\sigma^*\delta=c\widetilde{h}-e\delta$, we have $\varphi_*(\sigma^*\delta)
=c\varphi_*\widetilde{h}=c\widehat{h}.$
As $B'\neq B$, we have that $\varphi_*(B')$ is nonzero
and effective. Thus $\varphi_*(\sigma^*\delta)$ is a
nonzero element of $\overline{\operatorname{Eff}}(X^{(2)})$.
As $\widehat{h}$ is ample, we get $c>0$. Hence $a,b,c>0$.

Let $Y$ be the blow-up of $X^2$ along the diagonal, and
$\widetilde{B}\subset Y$ the exceptional divisor. We have a
commutative diagram
\begin{equation}\label{Bl_del X^2}
\begin{tikzcd}
Y \arrow[r,"\widetilde{q}"] \arrow[d,"\beta"']
& X^{[2]} \arrow[d,"\varphi"]\\
X^2 \arrow[r,"q"']
& X^{(2)}
\end{tikzcd}
\end{equation}
where $\widetilde{q}$ can be identified with the quotient map
under the natural action of $\mathbb{Z}/2\mathbb{Z}$ on $Y$,
induced by swapping the two factors of $X^2$; see
\cite[Section 2.1]{Wa}. This shows
\[
\widetilde{q}^*\delta
=c_1(\mathcal{O}_Y(\widetilde{B}))
\quad\text{and}\quad
\widetilde{q}^*\widetilde{h}
=(p_1\circ\beta)^*h+(p_2\circ\beta)^*h.
\]

\begin{claim}\label{claim:PQ}
We have
\begin{enumerate}
    \item[(i)] $\widetilde{h}^{2d-3}\delta=0$ in
    $H^*(X^{[2]})$.

    \item[(ii)] $\big((p_1\circ\beta)^*h-
    (p_2\circ\beta)^*h\big)\widetilde{q}^*\delta=0$
    in $H^*(Y)$.
\end{enumerate}
\end{claim}
\begin{proof}
\underline{$(i):$} By a similar proof as in Lemma~\ref{lem:first}$(ii)$, it suffices to show $(j^*\widehat{h})^{2d-3}=0,$
where $j:\varphi(B)\hookrightarrow X^{(2)}$ is the inclusion.
This follows as $\varphi(B)$ has dimension $d<2d-3$ for $d\geq 4$.

\medskip

\underline{$(ii):$} If $j:\widetilde{B}\hookrightarrow Y$ is the inclusion, then
$p_1\circ\beta\circ j=p_2\circ\beta\circ j$. Thus
\[
j^*\left((p_1\circ\beta)^*h-(p_2\circ\beta)^*h\right)=0
\quad\text{in }H^*(\widetilde{B}).
\]
Thus we have in $H_{4d-4}(Y)$,
\[
\begin{aligned}
&\left((p_1\circ\beta)^*h-(p_2\circ\beta)^*h\right)
\widetilde{q}^*\delta\cap[Y]\\
&=\left((p_1\circ\beta)^*h-(p_2\circ\beta)^*h\right)
c_1(\mathcal{O}_Y(\widetilde{B}))\cap[Y]\\
&=\left((p_1\circ\beta)^*h-(p_2\circ\beta)^*h\right)
\cap j_*[\widetilde{B}]\\
&=j_*\left(j^*\left((p_1\circ\beta)^*h-
(p_2\circ\beta)^*h\right)\cap[\widetilde{B}]\right)=0.
\end{aligned}
\]
Now $(ii)$ follows by Poincar\'e duality.
\end{proof}

Now we are ready to get a contradiction. Using
Claim~\ref{claim:PQ}, note that
\[
\begin{aligned}
0
&=\left((p_1\circ\beta)^*h-(p_2\circ\beta)^*h\right)^2
\widetilde{q}^*\sigma^*(\widetilde{h}^{2d-3}\delta)\\
&=\left((p_1\circ\beta)^*h-(p_2\circ\beta)^*h\right)^2
\widetilde{q}^*\left[(a\widetilde{h}-b\delta)^{2d-3}
(c\widetilde{h}-e\delta)\right]\\
&=a^{2d-3}c
\left((p_1\circ\beta)^*h-(p_2\circ\beta)^*h\right)^2
(\widetilde{q}^*\widetilde{h})^{2d-2}\\
&=a^{2d-3}c
\left((p_1\circ\beta)^*h-(p_2\circ\beta)^*h\right)^2
\left((p_1\circ\beta)^*h+(p_2\circ\beta)^*h\right)^{2d-2}\\
&=2a^{2d-3}c
\left(\binom{2d-2}{d}-\binom{2d-2}{d-1}\right)
(p_1\circ\beta)^*(h^d)(p_2\circ\beta)^*(h^d)\\
&=-\frac{2a^{2d-3}c}{d}\binom{2d-2}{d-1}
\beta^*\left(p_1^*(h^d)p_2^*(h^d)\right).
\end{aligned}
\]
Since $a,c>0$ and $\beta^*$ is an isomorphism on $H^{4d}$,
we get $p_1^*(h^d)p_2^*(h^d)=0
\text{ in }H^{4d}(X^2).$
This is impossible by the K\"unneth theorem, as $h^d$ is
nonzero in $H^{2d}(X)$ for $h$ ample in $N^1(X)$, a
contradiction.
\section{Proof of Theorems \ref{B} and \ref{C}}

We prove Theorems \ref{B} and \ref{C} in this section.

\textit{Proof of Theorem \ref{B}:}
The first statement follows by the same proof as in \cite[Proof of Theorem 5.1]{sarkar2026preservation}. We show the last statement, that is the triviality of $G_n(X)$ under the hypothesis. In fact, this part works for all $n\geq 2$ and $\dim X\geq 2$ satisfying the hypothesis. 

Let $\overline{F}\in G_n(X)$.
By \cite[Lemma 3.15]{bansal2025automorphisms}, $\overline{F}$ lifts to an $\mathfrak{S}_n$-equivariant
automorphism $F$ of $X^n$.
Also, $F$ is the identity on the small diagonal.
If $(i)$ holds, one easily sees that $F
=\operatorname{id}$ using
\cite[Theorem 5.2]{bansal2026tangent}.
Now suppose $(ii)$ holds.
If $h^1(X,\mathcal{O}_X)=0$, we are done by
\cite[Theorem C(i)]{bansal2025automorphisms}.
So suppose $h^1(X,\mathcal{O}_X)=1$.

The Albanese variety of $X$ is an elliptic curve $C$,
and let $a:X\to C$ be the Albanese morphism, after
choosing a base point.
Since $a^n:X^n\to C^n$ is the Albanese map of $X^n$,
$F$ induces an $\mathfrak{S}_n$-equivariant automorphism $F'$
of $C^n$, which is the identity on the small diagonal
in $C^n$.
By \cite[Corollary 5.3]{bansal2025automorphisms}, $F'$ is a permutation of factors.
As $F'$ is $\mathfrak{S}_n$-equivariant, we get
$F'=\operatorname{id}$ if $n\geq 3$.
If $n=2$, we can compose $F$ with the interchange
of the two factors to assume $F'=\operatorname{id}$; this new $F$ is also
$S_2$-equivariant.
Thus, in any case, assume $F'=\operatorname{id}$.
So $F$ is over $C^n$.
We proceed to show that $F=\operatorname{id}$.

We have a natural homomorphism from $\operatorname{Aut}^0(X^{n-1})$ to the Albanese variety $C^{n-1}$ of $X^{n-1}$,
whose kernel $G$ is affine by \cite[Theorem 2.11]{Popa2010DerivedBGG}.
From now on, the proof is similar to the proof of
\cite[Theorem 5.2]{bansal2026tangent} using \cite{urata1981holomorphic},
but easier as $F$ is $\mathfrak{S}_n$-equivariant.
We describe it below.

Define $f,\alpha:X^n\to X^{n-1}$ and
$g,\beta:X^n\to X$ by
\[
F(\underline{x},t)=(f(\underline{x},t),g(\underline{x},t)),\qquad
F^{-1}(\underline{x},t)=(\alpha(\underline{x},t),\beta(\underline{x},t))
\]
for $\underline{x}\in X^{n-1}$ and $t\in X$.
As $F$ is over $C^n$, we get
\begin{equation}\label{FoverC}
a^{n-1}f(\underline{x},t)=a^{n-1}(\underline{x}),\quad
ag(\underline{x},t)=a(t),\quad a^{n-1}\alpha(\underline{x},t)=a^{n-1}(\underline{x}),\quad
a\beta(\underline{x},t)=a(t).
\end{equation}

For $(s,t)\in X^2$, define an endomorphism $h_{s,t}$
of $X^{n-1}$ by
\[
h_{s,t}(\underline{x})=\alpha(f(\underline{x},s),g(\underline{x},t)).
\]
Using \eqref{FoverC}, one
sees that $h_{s,t}$ is over $C^{n-1}$, thus the map
on the Albanese variety of $X^{n-1}$ induced by $h_{s,t}$
is the identity.
As $h_{s,s}=\operatorname{id}$ for all $s\in X$,
each $h_{s,t}$ lies in the connected component of the
identity in the endomorphism scheme of $X^{n-1}$.
Thus $h_{s,t}\in\operatorname{Aut}^0(X^{n-1})$, see
\cite[Page 4]{brion2014automorphisms}.
This shows that $h_{s,t}\in G$ for all $s,t\in X$.
As $G$ is affine, the map $X^2\longrightarrow G$ given by $(s,t)\longmapsto h_{s,t}$
must be constant, so $h_{s,t}=\operatorname{id}$
for all $s,t\in X$.

This implies
$(f(\underline{x},s),g(\underline{x},t))\in F(\{\underline{x}\}\times X)$
for all $\underline{x}\in X^{n-1}$ and $s,t\in X$. Thus,
\[
f(\underline{x},X)\times g(\underline{x},X)\subseteq F(\{\underline{x}\}\times X).
\]
The reverse inclusion is obvious, so
\[
f(\underline{x},X)\times g(\underline{x},X)=F(\{\underline{x}\}\times X)\cong X.
\]
Moreover, $g(\underline{x},X)$ is not a point, as
$ag(\underline{x},X)=a(X)=C$ by \eqref{FoverC}.
Now the indecomposability of $X$ forces $f(\underline{x},X)$
to be a point.
This is true for all $\underline{x}\in X^{n-1}$, thus the map
$f(\underline{x},t)$ is independent of $t$.

Write $F=(F_1,F_2,\ldots,F_n)$, where $F_i:X^n\to X$.
We have shown that each $F_i$ for $i\neq n$ is
independent of $x_n$, where an element of $X^n$ is
written as $(x_1,\ldots,x_n)$.
By $\mathfrak{S}_n$-equivariance of $F$, we get that $F_i$ is
independent of $x_j$ for all $(i,j)$ with $i\neq j$.
Thus $F_i(x_1,\ldots,x_n)=f_i(x_i)$ for some
$f_i:X\to X$.
Now each $f_i=\operatorname{id}$, as $F$ is the
identity on the small diagonal.
\qed

\textit{Proof of Theorem \ref{C}:}
The proof of Theorem \ref{C} is very similar to the proof of Theorem \ref{A}. We could have done both proofs together at the same time, but the notation would be a bit complicated in that case. So, in this section we outline what extra work is needed for the proof of Theorem \ref{C}. Note that by \cite[Remark 3.14]{bansal2025automorphisms} it suffices to show any isomorphism $X^{[n]}\to Y^{[n]}$ preserves the big diagonals. This is what we will prove.

Note that $h^1(X^{[n]},\mathcal{O}_{X^{[n]}})
=h^1(X,\mathcal{O}_X),$
by the same argument as in the beginning of
\cite[Section 3]{fogarty1968algebraic}.
Together with the analogous statement for $Y$, this
shows that $X$ and $Y$ have the same irregularity, say $q$.

\medskip

\underline{Case 1: $q>0$.}

If both $X$ and $Y$ have Albanese dimension $1$, then
the same proof as in Case 1 of \S 4 works.
If one of them, say $Y$, has Albanese dimension $\geq 2$, then the same proof as in Case 2 of
\S 4 completes the proof.

\medskip

\underline{Case 2: $q=0$.}

Suppose $\sigma:X^{[n]}\to Y^{[n]}$ is an isomorphism,
$B_X$ and $B_Y$ are the big diagonals in $X^{[n]}$
and $Y^{[n]}$, respectively, and $\sigma(B_X)\neq B_Y$.
We want to get a contradiction.
Similarly as in the beginning of \S 5, we can
define a subspace $W$ of $N^1(X)_{\mathbb{Q}}$ of
dimension $\rho-1$.
By \eqref{Pic decomposition}, we have
$\rho(X)=\rho(Y)$, call it $\rho$.
We can define $L\in\operatorname{Pic}(X)$ and
$a\in\mathbb{Z}$ similarly.
Now the same proof as in \S 5 shows that $\rho=1$.
Again, by the same proof, we have $n=2$ and $d\geq 4$.

Similarly, we can define $a,b,c,e\in\mathbb{Z}$ and
show that $a,b,c>0$.
Now a similar argument using the cohomology ring
gives a contradiction.
\qed
\section{Acknowledgement}
 I thank Prof. János Kollár for insightful discussions.
\printbibliography
\vspace{40pt}
\begin{flushleft}
{\scshape Department of Mathematics, Fine Hall, Princeton University, Princeton, NJ 08540, USA}.

{\fontfamily{cmtt}\selectfont
\textit{Email address: ss6663@princeton.edu} }
\end{flushleft}
\end{document}